\documentclass[11pt,a4paper]{article}
\usepackage[margin=26mm]{geometry}
\usepackage{amsmath,amssymb,amsthm,mathtools}
\usepackage{microtype}
\usepackage{needspace}
\usepackage[hidelinks,bookmarksnumbered]{hyperref}
\hypersetup{pdftitle={Improved bounds for off-diagonal Ramsey numbers},
 pdfauthor={Kaizhe Chen},
 pdfsubject={Ramsey numbers of complete graphs},
 pdfkeywords={Ramsey numbers, independence number, finite geometry, entropy, eigenvalues}}
\allowdisplaybreaks[1]
\numberwithin{equation}{section}
\newtheorem{theorem}{Theorem}[section]
\newtheorem{lemma}[theorem]{Lemma}
\newtheorem{proposition}[theorem]{Proposition}
\newcommand{\E}{\mathbb E}
\newcommand{\Prob}{\mathbb P}
\newcommand{\ind}{\mathbf 1}
\newcommand{\PG}{\mathrm{PG}}

\newcommand{\cE}{\mathcal E}
\newcommand{\arx}[1]{\href{https://arxiv.org/abs/#1}{\mbox{arXiv:#1}}}
\newcommand{\doi}[2]{\href{https://doi.org/#1}{#2}}

\newcommand{\F}{\mathbb F}
\newcommand{\Ent}{\mathsf H}
\newcommand{\MI}{\mathsf I}

\newcommand{\supp}{\operatorname{supp}}
\newtheorem{corollary}[theorem]{Corollary}
\newcommand{\op}{\mathrm{op}}
\newcommand{\HS}{\mathrm{HS}}
\title{Improved bounds for off-diagonal Ramsey numbers}
\author{Kaizhe Chen\thanks{Department of Mathematics, Princeton University, Princeton, USA. Email: kc8556@princeton.edu}}
\date{}

\begin{document}
\renewcommand{\textasteriskcentered}{\ensuremath{\ast}}
\maketitle

\begin{abstract}
We prove that the off-diagonal Ramsey number \(r(4,t)\) satisfies \(r(4,t)=\Omega(t^3/(\log t)^2)\). Together with the upper bound of Ajtai, Koml\'os and Szemer\'edi, this shows that
\[
  r(4,t)=\Theta\!\left(\frac{t^3}{(\log t)^2}\right),
\]
confirming a conjecture of Mattheus and Verstra\"ete.

We also obtain upper and lower bounds for \(r(s,t)\) when \(s\) is allowed to grow with \(t\). In particular, there exists an absolute constant \(C\) such that, uniformly for \(4\le s\le t/(\log t)^C\),
\[
  r(s,t)=\frac{t^{s-1}}{s^s}\left(\log \frac{t}{s}\right)^{2-s+o(s)},\qquad \text{as } t\to\infty.
\]
This improves the previous error term from \((t/s)^{o(s)}\) to \((\log(t/s))^{o(s)}\).
\end{abstract}

\section{Introduction}

For integers \(s,t\ge 2\), let \(r(s,t)\) be the least integer \(n\) such that every \(K_s\)-free graph on \(n\) vertices contains an independent set of size \(t\). In 1935, Erd\H{o}s and Szekeres~\cite{ES} proved that \(r(s,t)\le\binom{s+t-2}{s-1}\).

In the diagonal case \(s=t\), this upper bound and the classical probabilistic argument of Erd\H{o}s~\cite{Erdos} give
\[
  \left(\frac{1}{e\sqrt{2}}+o(1)\right)t\,2^{t/2}\le r(t,t)\le 4^t.
\]
In 1975, Spencer~\cite{Spencer75} used the Lov\'asz local lemma to double the leading constant in the lower bound to \(\sqrt{2}/e\). The first exponential improvement on the upper bound came in 2023 with the breakthrough of Campos, Griffiths, Morris and Sahasrabudhe~\cite{CGMS}, who proved that \(r(t,t)\le (4-c)^t\) for some absolute constant \(c>0\). For improvements to the constant \(c\), see~\cite{CFW,GNNW,LW,ZBS}.

Erd\H{o}s' probabilistic argument also applies when \(t=\lfloor Cs\rfloor\) for a fixed \(C>1\). In this regime, Ma, Shen and Xie~\cite{MSX} used random geometric graphs to obtain the first exponential improvement on the resulting lower bound.

We now turn to off-diagonal Ramsey numbers, where \(t/s\to\infty\). We begin with the case in which \(s\ge 3\) is fixed. Here the Erd\H{o}s--Szekeres bound gives \(r(s,t)=O_s(t^{s-1})\). In 1980, Ajtai, Koml\'os and Szemer\'edi~\cite{AKS} improved this to \(r(s,t)=O_s(t^{s-1}/(\log t)^{s-2})\). The upper bound
\[
  r(s,t)\le (1+o(1))\frac{t^{s-1}}{(\log t)^{s-2}}
\]
is due to Shearer~\cite{Shearer} for \(s=3\) and to Li, Rousseau and Zang~\cite{LRZ} for \(s\ge 4\). Recently, Ma and Yang~\cite{MY} proved that for every fixed \(s\ge 3\),
\[
  r(s,t)\le\left(\frac{1}{(s-2)!}+o(1)\right)\frac{t^{s-1}}{(\log t)^{s-2}}.
\]

In 1977, Spencer~\cite{Spencer} applied the Lov\'asz local lemma to obtain the lower bound \(r(s,t)=\Omega_s((t/\log t)^{(s+1)/2})\). The \(K_s\)-free process improves this bound by a factor of \((\log t)^{1/(s-2)}\), as shown by Bohman~\cite{Bohman} for \(s=4\) and by Bohman and Keevash~\cite{BK} for \(s\ge 5\). For \(s\ge 5\), Spencer's exponent \((s+1)/2\) remained the best known for nearly half a century. In a recent breakthrough, Brada\v{c}~\cite{Bradac} used ordered sequences of flags (incident point--hyperplane pairs) in projective space to obtain the correct power of \(t\) for every fixed \(s\ge 3\). He proved that
\[
  r(s,t)=\Omega_s\!\left(\frac{t^{s-1}}{(\log t)^{2s-4}}\right).
\]
Two preprints by OpenAI~\cite{OAI5,OAI6} subsequently established \(r(s,t)=t^{s-1}/(\log t)^{s-2+o(1)}\) for \(s\ge 5\). More recently, the online notes of Davis~\cite{Davis} show that, for every fixed \(s\ge 4\), $r(s,t)=\Omega_s(t^{s-1}/(\log t\,\log\log t)^{s-2})$. He also shows that this bound is optimal up to a constant factor for the ordered flag construction over prime fields. For a survey of recent developments in Ramsey theory, see Morris~\cite{Morris}.

For \(s=3\), Kim~\cite{Kim} proved in 1995 that \(r(3,t)=\Theta(t^2/\log t)\). A short proof was recently given by Harris, Hefty, Horn, King and Pfender~\cite{Harris}. Campos, Jenssen, Michelen and Sahasrabudhe~\cite{Campos} obtained a lower bound of \((1/3+o(1))t^2/\log t\). In a significant advance, Hefty, Horn, King and Pfender~\cite{Hefty} raised the leading constant to its conjectured value, proving that
\[
  r(3,t)\ge\left(\frac12+o(1)\right)\frac{t^2}{\log t}.
\]

Our first result concerns the case \(s=4\). The classical bound~\cite{AKS} gives \(r(4,t)=O(t^3/(\log t)^2)\), while Bohman~\cite{Bohman} proved that \(r(4,t)=\Omega(t^{5/2}/(\log t)^2)\). Mattheus and Verstra\"ete~\cite{Mattheus} were the first to obtain the correct power of \(t\) in the lower bound. Using a Hermitian unital and a sampling argument, they proved that
\[
  r(4,t)=\Omega\!\left(\frac{t^3}{(\log t)^4}\right).
\]
For another proof, see Han, Ihringer and Van Maldeghem~\cite{Han}, who used the sampling theorem of Mubayi and Verstra\"ete~\cite{Mubayi}.
Chen~\cite{Chen} and, subsequently, Lin and Zhang~\cite{Lin} used the lower bound for \(r(5,t)\) from~\cite{OAI5} to show that $r(4,t)\ge t^3/(\log t)^{2+o(1)}$.

Our first theorem removes the factor \((\log\log t)^2\) from the denominator of the lower bound on $r(4,t)$. Together with the upper bound in~\cite{AKS}, this determines the order of magnitude of \(r(4,t)\), confirming a conjecture of Mattheus and Verstra\"ete~\cite{Mattheus}.

\begin{theorem}\label{thm:main}
There is an absolute constant \(c>0\) such that
\[
  r(4,t)\ge c\,\frac{t^3}{(\log t)^2}.
\]
\end{theorem}

We next consider the case in which \(s\) grows with \(t\). Combining estimates for different ranges of \(s\), Morris~\cite{Morris} showed that \(r(s,t)\le e^{-\delta s}\binom{s+t-2}{s-1}\) for some absolute constant \(\delta>0\), all sufficiently large \(t\) and every \(3\le s\le t\).
Brada\v{c}~\cite{Bradac} proved that
\[
  r(s,t)=\left(\frac ts\right)^{s+o(s)}
  \qquad\text{as } s,t/s\to\infty.
\]
For \(s\le t/(\log t)^C\), where \(C\) is a sufficiently large absolute constant, our next two results improve the error term from \((t/s)^{o(s)}\) to \((\log(t/s))^{o(s)}\). For instance, when \(s=\lfloor t^\beta\rfloor\) for any fixed \(0<\beta<1\), we obtain \(r(s,t)^{1/s}=t^{1-\beta}(\log t)^{-1+o(1)}\).

\Needspace{7\baselineskip}
\begin{theorem}\label{th:lower}
There exist absolute constants \(c,A>0\) such that, for all \(4\le s\le t/20\),
\[
  r(s,t)\ge\max\left\{
  t\left(\frac{t}{s\log t\,(\log\log t)^A}\right)^{s-2},
  \left(\frac{ct}{s\log(t/s)\log\log(t/s)}\right)^{s-2}
  \right\}.
\]
\end{theorem}

We mention that the second bound in Theorem \ref{th:lower} overtakes the first as \(s\) passes a threshold of order \(\log t/\log\log\log t\).

\begin{theorem}\label{th:upper}
There are absolute constants \(C,A>0\) such that for \(4\le s\le t/(\log t)^C\),
\[
  r(s,t)\le t\left(\frac{At}{s\log(t/s)}\right)^{s-2}.
\]
\end{theorem}

Combining Theorems~\ref{th:lower} and~\ref{th:upper} gives the following corollary. We believe that Theorem \ref{th:upper}, and hence Corollary \ref{cor:uniform}, holds whenever $t/s\to \infty$.

\begin{corollary}\label{cor:uniform}
There exists an absolute constant \(C\) such that, uniformly for \(4\le s\le t/(\log t)^C\),
\[
  r(s,t)=\frac{t^{s-1}}{s^s}\left(\log \frac{t}{s}\right)^{2-s+o(s)},\qquad \text{as } t\to\infty.
\]
\end{corollary}

It might also be interesting to reduce the error term in Corollary~\ref{cor:uniform} from \((\log(t/s))^{o(s)}\) to \(C^s\) for some absolute \(C>1\), as Theorem~\ref{th:upper} already gives the required upper bound in the stated range.

We prove Theorem~\ref{thm:main} in Section~\ref{sec:construction}, Theorem~\ref{th:lower} in Sections~\ref{sec:two}--\ref{sec:flags}, and Theorem~\ref{th:upper} in Sections~\ref{sec:upper}--\ref{sec:third}.

\section{The order of \texorpdfstring{\(r(4,t)\)}{r(4,t)}}\label{sec:construction}

\subsection{The construction}

Let \(q\) be a large integer, \(n=\lfloor q^3\log q\rfloor\) and \(h=\lceil 3\log_2 q\rceil\).
Starting with \(n\) vertices at depth zero of a binary tree, split each node as evenly as possible
into a left and a right child, stopping at depth \(h\). Identify each node \(w\) at depth \(l\)
with its vertex set, so that
\[
 |w|\le \lceil 2^{-l}n\rceil\le 2q^3 2^{-l}\log q.
\]
Each leaf has \(O(\log q)\) vertices. All implicit constants in this section are absolute.

At each depth \(0\le l<h\), put $Q_l=2^{\lfloor\log_2 q-l/10\rfloor}$ and $M_l=Q_l^2+Q_l+1$.
Thus, \(\tfrac12 q2^{-l/10}<Q_l\le q2^{-l/10}\) and \(Q_l>\tfrac12 q^{7/10}\).
At every node of depth \(l<h\) independently assign to each vertex in its left child a uniform
point of \(\PG(2,Q_l)\), and to each in its right child a uniform line. Write \(z_l(x)\) for the
label of \(x\). The two sides are interchangeable by duality. Each vertex also marks each of
the \(Q_l+1\) neighbours of its label in the incidence graph independently with probability $\rho_l=10^{-6}/(l+1)^2$.
All choices of marks are independent given the labels, even across vertices with the same label.

For \(x,y\) in a node \(w\) at depth \(l\), call \(a<l\) a \emph{hit} if their labels at depth
\(a\) are distinct and both vertices mark the unique common neighbour of those labels.
Call the pair \emph{available} at \(w\) if its labels are distinct at every depth \(a<l\)
and there is at most one hit. Join two vertices separating at \(w\) if they are available
there and each marks the other's label at depth \(l\). Put no edges inside leaves.

The resulting graph \(G\) is \(K_4\)-free. At the first split of a four-clique, labels within either child must
be distinct for the pairs to be available later. A \(2+2\) split would put two distinct points
on each of two distinct lines. After a \(1+3\) split the triple must split as \(1+2\). The final
pair would then have two hits, witnessed by the labels of the two singletons.

\subsection{The independence number}\label{sec:finish}

For a large absolute constant \(C\) put \(T_l=Cq\,2^{-l/20}\log q\) for \(0\le l\le h\).
We use the bounds
\begin{equation}\label{eq:ratios}
 T_l/C\gg q^{17/20}\log q,\qquad
 Q_l\log q/\rho_l^2\ll T_l/C,\qquad
 \frac{|w|}{Q_aQ_bT_l}\ll C^{-1}2^{-3l/4}\quad(a,b<l),
\end{equation}
where \(w\) is at depth \(l\) and the last estimate includes \(a=b\). They follow directly
from the definitions and \((l+1)^4 2^{-l/20}=O(1)\).

\begin{lemma}\label{lem:split}
Let \(U,V\) be fixed subsets of the left and right children of \(w\), of sizes \(u,v\) in
\([T_l,q^{1.1}]\). Given any choices at strict ancestors making at least
\(uv/2\) pairs in \(U\times V\) available, the probability of no edge between \(U,V\) is at most
\(q^{-\min(u,v)/100}\).
\end{lemma}
\begin{proof}
Write \(Q=Q_l\), \(M=M_l\), \(\rho=\rho_l\). At least \(v/3\) vertices in \(V\) have \(u/4\)
or more available partners in \(U\). Fix one of these vertices and expose its partners'
labels and marks in turn. Give each line \(\ell\) weight
\[
 w_\ell=(1-\rho)^{k_\ell},
 \qquad k_\ell=\#\{\text{distinct point labels of exposed partners marking }\ell\}.
\]
Then \(W/M\), where \(W=\sum_\ell w_\ell\), is the probability that the fixed vertex
avoids all exposed partners.

While \(W\ge Q^{9/5}\), a fresh uniform point \(z\) has
\(S_z=\sum_{\ell\ni z}w_\ell\ge W/(2Q)\) except with probability \(O(Q/W)\). Indeed the
incidence matrix \(B\) satisfies \(B^{\mathsf T}B=QI+\ind\ind^{\mathsf T}\), giving~\cite{Vinh}
\[
 \E S_z=(Q+1)W/M,\qquad
 \operatorname{Var} S_z\le Q\sum_\ell w_\ell^2/M\le QW/M .
\]
The probability of a repeated point is at most \(u/M\). For a new point with \(S_z\ge W/(2Q)\),
the marked lines have total weight at least \(\rho S_z/2\) except with probability
\(e^{-\Omega(\rho^2 S_z)}\) by Hoeffding's inequality~\cite{Hoeffding}, since \(w_\ell\le1\).
Thus each exposure reduces \(W\) by a fraction at least \(\rho^2/(4Q)\) except with
conditional probability at most \(q^{-1/4}\).

By~\eqref{eq:ratios}, \(u/8\) such successes would give \(W\le M q^{-3}\).
A final weight at least \(Q^{9/5}\) therefore requires at least \(u/8\) failures.
Take a union bound over their positions and the vertices tested, then expose the independent
choices in \(V\). The desired probability is at most
\[
 v2^u q^{-u/32}+(Q^{9/5}/M)^{v/3}\le q^{-\min(u,v)/100}.
 \qedhere
\]
\end{proof}

\begin{lemma}\label{prop:available}
With probability \(1-o(1)\), at every internal node and for every \(U,V\) as in
Lemma~\ref{lem:split}, at least half the pairs in \(U\times V\) are available.
\end{lemma}
\begin{proof}
It suffices by averaging to consider \(u=v=\lceil T_l\rceil\). Take \(\mu\) uniform on
\(U\cup V\). We bound the probability that independent \(x,y\sim\mu\) are unavailable by
\(1/4\), since with probability \(1/2\) they lie on opposite sides. At each \(a<l\) call
the labels of vertices in \(w\) points, using duality if necessary.

First expose all labels. With probability \(1-o(1)\) the fraction under \(\mu\) of vertices
whose label at \(a\) is a given point, or whose labels at distinct depths \(a,b<l\) lie on
two given lines, is at most
\[
 O(C^{-1}2^{-3l/4}+\log q/T_l).
\]
Indeed, in all of \(w\) the counts are binomial with means \(\xi\ll |w|/Q_a^2\) or
\(\xi\ll |w|/(Q_a Q_b)\), respectively. Each exceeds \(2\xi+30\log q\) with probability
at most \(e^\xi 2^{-2\xi-30\log q}\le q^{-20}\). Use~\eqref{eq:ratios} and a union bound
over \(O(q^7\log^2 q)\) tests. For a point at one depth and a line at another, the mean is
\(O(|w|/(Q_a^2 Q_b))=O(\log q)\), so this fraction is only \(O(\log q/T_l)\).
In particular the probability of any label equality is \(O(C^{-1})+o(1)\).

At depth \(a\) call points of mass above \(\tau=(\log q)^{-16}\) heavy, and let
\(\lambda\) be the label law with these atoms deleted. Put \(\sigma=(\log q)^{-6}\).
Fewer than \(2/\sigma\) lines have \(\lambda\)-mass at least \(\sigma\), and the sum of their
masses is at most \(2\). Indeed any \(k\) lines have total mass at most
\(1+\binom k2\tau\), since each pair meets in a point. Take \(k=\lceil2/\sigma\rceil\).

We claim that simultaneously for all choices, hits on lines of \(\lambda\)-mass below
\(\sigma\) with at least one nonheavy endpoint have probability at most \(4\rho_a\).
Indeed, orient the pair so that \(y\) has a nonheavy label. For each \(x\) and each such
line \(\ell\) through \(z_a(x)\), give the indicator that \(x\) marks \(\ell\) weight
\[
 \mu(x)\,\mu\{y:z_a(y)\in\ell\setminus\{z_a(x)\},\ z_a(y)\text{ nonheavy}\}.
\]
The weights sum to at most one and each is at most \(\sigma/T_l\). Conditional on the
labels the indicators are independent, even across equal labels. Their weighted sum
dominates the probability of the oriented event and exceeds \(2\rho_a\) with probability
at most \(\exp(-\rho_a T_l/(3\sigma))\) by the weighted Chernoff bound~\cite{AS}
(rescale the weights to \([0,1]\)). Since \(\rho_a/\sigma\gg(\log q)^4\), we may sum
over the \(q^{O(T_l)}\) choices at each depth and count both orientations.

Exclude these hits. Also exclude hits with two nonheavy endpoints on lines with
\(\lambda\)-mass in \([\sigma,\rho_a)\), of probability at most
\(\sum_{\sigma\le\lambda(\ell)<\rho_a}\lambda(\ell)^2\le2\rho_a\).
For each remaining hit, either both endpoints are heavy or their line has mass at least \(\sigma\).
If neither is heavy, both lie on a line of mass at least \(\rho_a\).

Thus two remaining hits require one of the following coincidences at distinct depths.
\begin{itemize}
\item A vertex is heavy at one depth and heavy or on a line of mass at least \(\sigma\)
at the other. This costs \(o(1)\) in total by the point--line bound above, since there are
only \((\log q)^{O(1)}\) choices and any point can be covered by a line.
\item A vertex lies on lines of mass at least \(\rho_a,\rho_b\) at the two depths. There
are at most \(2/\rho_a\) such lines at \(a\). The two-line bound gives total cost
\(O((l+1)^6 2^{-3l/4}/C)+o(1)\).
\end{itemize}
Including equal labels and excluded hits, the probability is at most
\(6\sum_a\rho_a+O(C^{-1})+o(1)<1/4\) for large \(C\) and then large \(q\).
\end{proof}

\begin{proof}[Proof of Theorem~\ref{thm:main}]
Fix \(C\) as above and let \(\cE\) be the event in Lemma~\ref{prop:available}. Take any set \(S\)
of \(s=\lceil A q\log q\rceil\le q^{1.1}\) vertices, where \(A=40^{401}C\). At each internal node \(w\) designate
the child containing fewer elements of \(S\), breaking ties to the left. Write \(s_w\) for this
smaller count. Call \(w\) large if \(s_w\ge T_l\).

Let \(b_x\) count the large nodes at which \(x\) belongs to the designated child. We claim
\[
 \sum_{x\in S}40^{-b_x}\le40T_0,\qquad
 \sum_{w\ \mathrm{large}}s_w=\sum_{x\in S}b_x\ge400s.
\]
For the first inequality use induction up the tree, counting only large nodes in the current
subtree. The bound \(40T_l\) holds at leaves by their size. At a large node the designated child's
weight is divided by \(40\), and otherwise it is at most \(T_l\). Thus the total is at most
\(40T_{l+1}+T_l\le40T_l\). The second inequality follows by AM--GM since \(40T_0/s\le40^{-400}\).

Expose labels and marks from the root down. At each large \(w\), the event that at least half the cross pairs
of \(S\) are available and none is an edge has conditional probability at most \(q^{-s_w/100}\) by
Lemma~\ref{lem:split}, since availability is already determined. On \(\cE\), independence of \(S\) requires
every such event. Successive conditioning and a union bound give
\[
 \Prob(\alpha(G)\ge s)\le\Prob(\cE^c)+\binom ns q^{-4s}=o(1).
\]
Since the graph is \(K_4\)-free, taking \(q=\lfloor t/(2A\log t)\rfloor\) gives \(s\le t\) and
\[
 r(4,t)>\lfloor q^3\log q\rfloor\sim \frac{t^3}{8A^3(\log t)^2}.
 \qedhere
\]
\end{proof}

\Needspace{8\baselineskip}

\section{Two constructions in projective space}\label{sec:two}

Let \(q\) be a prime power and \(d\ge3\) an integer. We identify the points of \(\PG(j-1,q)\) with
the one-dimensional subspaces of \(\F_q^j\), and the hyperplanes with the points of its dual. We
write \(a\perp b\) if the point \(a\) lies in the hyperplane \(b\). Throughout the proof of
Theorem~\ref{th:lower}, dimensions refer to vector spaces. Put
\[
 Q_j=\frac{q^j-1}{q-1},\qquad H=d\log q,\qquad Z=\log\log q.
\]

We use the following two constructions of Brada\v{c}~\cite[Sections~2.4 and~2.5]{Bradac}. In each
case we choose a list of \(N\) point--hyperplane pairs \((a_i,b_i)\) independently and uniformly
from the indicated set, and define a graph on \(\{1,\ldots,N\}\).

\begin{enumerate}
\item[\rm (i)] In dimension \(d+1\), choose incident pairs and join \(i<j\) if \(a_i\perp b_j\) and
\(a_j\not\perp b_i\).
\item[\rm (ii)] In dimension \(d\), choose nonincident pairs and join \(i<j\) if \(a_i\perp b_j\).
\end{enumerate}

On an ordered clique the points are linearly independent. In (i), each point after the first lies
outside the preceding hyperplane, which contains all earlier points. In (ii), the evaluation matrix
\((b_j(a_i))_{i,j}\) is triangular with nonzero diagonal. Hence both clique numbers are at most
\(d\), since in (i) all clique points lie in the last hyperplane.

\begin{proposition}\label{th:main}
There is an absolute constant \(B>0\) such that, for all sufficiently large primes \(q\) and all
integers \(3\le d\le\log q\), some graph in \({\rm (i)}\) has at least \(q^d H e^{-Bd}\) vertices
and independence number at most \(BqHZ^B\).
\end{proposition}

\begin{proposition}\label{th:long}
There is an absolute constant \(B>0\) such that, for all sufficiently large powers of two \(q\) and
all integers \(d\ge(\log q)/Z\), some graph in \({\rm (ii)}\) has at least \(q^{d-1}H e^{-Bd}\)
vertices and independence number at most \(BqHZ\).
\end{proposition}

We prove Proposition~\ref{th:long} in Section~\ref{ap:long} and Proposition~\ref{th:main} in
Sections~\ref{sec:pairs} and~\ref{sec:flags}.

\begin{proof}[Proof of Theorem~\ref{th:lower}]
Write \(d=s-1\), \(h=\log(t/s)\), \(z=\log h\) and take \(B\ge2\) valid for both propositions. For
large \(h\) choose
\[
 \frac{t}{4Bshz^\beta}\le q\le \frac{t}{2Bshz^\beta},
\]
a prime for (i) with \(\beta=B\) by Bertrand's postulate, a power of two for (ii) with \(\beta=1\).
Then \(\log q=h-O_B(z)\), \(Z\sim z\), and \(BqHZ^\beta\le t/2\). Thus the propositions give, for
some absolute \(c_0>0\),
\begin{align*}
 r(s,t)&\ge t\left(\frac{c_0t}{shz^{2B}}\right)^{s-2} &&\text{if } d\le h/2,\\
 r(s,t)&\ge \left(\frac{c_0t}{shz}\right)^{s-2} &&\text{if } d\ge 2h/z.
\end{align*}
In the first range \(d\le\log q\) and \(q^dH=q^{s-2}(qH)\) with \(qH\gg_B t/z^B\). In the second
\(d\ge(\log q)/Z\).

The ranges overlap. Below the overlap the first estimate implies the second since
\(z^{(2B-1)(s-2)}\le e^{O_B(h\log z/z)}\le t\). Above it \(\log t=h+\log s\le4(s-2)\), so the
second gives the first with \(e^{-4}c_0\) in place of \(c_0\). Take \(A=2B+1\) and use
\(h\le\log t\). For bounded \(h\ge\log20\), increase \(A\) and decrease \(c\) until both bases are
at most one, and use \(r(s,t)\ge t\).
\end{proof}

We use an incidence estimate in both constructions. In dimension \(j\) let \(M\) be the
incidence matrix and \(J\) the all-ones matrix. Counting the hyperplanes through one or two
points gives
\[
 (qM-J)(qM-J)^{\mathsf T}=q^j I-(q-1)J.
\]
In particular \(M\) scales norms on mean-zero vectors by \(q^{(j-2)/2}\).
For a point law \(\alpha\) with atoms at most \(1/u\) and real hyperplane weights \(v_G\),
\begin{align}
 \sum_G(q\alpha(G)-1)^2 &\le q^j/u,\label{eq:mix}\\
 \sum_x\left(\sum_{G\ni x}v_G-q^{-1}\sum_G v_G\right)^2
 &\le q^{j-2}\sum_G v_G^2.\label{eq:mixw}
\end{align}
If a hyperplane law has atoms at most \(1/v\) and incidence probability at most \(1/(2q)\)
against \(\alpha\), Cauchy--Schwarz in~\eqref{eq:mix} gives \(uv\le4q^j\).

Write \(\Ent(X)\) for entropy in nats and \(\MI(X;Y)\) for mutual information. We use the following
observation, as in~\cite[Lemma~2.4]{OAI6}.

\begin{lemma}\label{lem:subseq}
Let \(X_1,\ldots,X_N\) be independent and uniform on a set of size \(M\), and let \(F\) be a
subsequence of deterministic length \(\ell\) chosen by any rule. If the selection involves at most
\(b\) successive conditionings, each on an event of conditional probability at least \(1/2\), then
\[
 \Ent(F)\ge\ell\log\frac{M\ell}{eN}-b\log 2.
\]
\end{lemma}
\begin{proof}
For any fixed value of \(F\), its entries must occur in order at some \(\ell\) positions in the
original sequence. Its probability is therefore at most \(2^b\binom N\ell M^{-\ell}\). The bound
follows from \(\binom N\ell\le(eN/\ell)^\ell\).
\end{proof}

We measure description length by the logarithm of the number of possible messages, in nats unless
specified otherwise. The following observation lets us fix all sampling tables in advance.

\begin{lemma}\label{lem:menu}
A trial of known law offers a family of tuples of subsets of a ground set of size \(n\), each tuple
having at most \(m\) entries. For a list of at most \(m\) tests, each comparing a weighted sum over
one entry to a threshold, the trial succeeds if some tuple passes every test. For
\(m,n\le e^{O(H)}\) there is a fixed list of trials such that for any tests with success
probability \(p>0\), a successful trial can be specified by an index of length \(\log(1/p)+O(H)\).
\end{lemma}
\begin{proof}
On a given entry one test has at most \((2^n+1)^{n+1}\) truth tables on all subsets. Indeed,
perturb its threshold to avoid ties and count the regions of \(2^n\) hyperplanes in the
\((n+1)\)-dimensional parameter space. Adding hyperplanes one at a time gives at most
\(\sum_{i=0}^{n+1}\binom{2^n}{i}\) regions, since each splits at most as many regions as the
preceding ones induce on it. Hence there are at most \(\exp(L)\) success conditions for some
\(L=e^{O(H)}\). For each such condition of probability \(p>0\), the probability that the first
\(\lceil 2L/p\rceil\) independent trials all fail is at most \(e^{-2L}\). A union bound proves the
claim.
\end{proof}

\section{Nonincident pairs}\label{ap:long}

Let \(q\) be a sufficiently large power of two and \(d\ge(\log q)/Z\). In construction (ii) take
\[
 N=\lfloor q^{d-1}H e^{-d}\rfloor,\qquad k=\lceil A_0qHZ\rceil,
\]
where \(A_0\) is a large absolute constant. An independent set gives a \emph{compatible} word,
meaning a sequence of nonincident pairs with \(a_i\not\perp b_j\) whenever \(i<j\).

\begin{lemma}\label{lem:test}
Let \(K\ge\log q\). Suppose sets \(A,T\) of points and hyperplanes satisfy
\[
 |A||T|\ge q^d e^{-C_0K},\qquad \Prob_{A\times T}(a\perp b)\le 1/(2q)
\]
under uniform sampling. Given any domain \(V\) of hyperplanes and \(1\le g\le 2H+10\), we can
describe a subset of \(V\) containing every member disjoint from \(A\), of size at most
\[
 e^{O(K)}q^d/|A|+|V|e^{-g},
\]
using \(O(H^2+qgK)\) nats. The constants depend only on \(C_0\).
\end{lemma}
\begin{proof}
Fix vector representatives and let \(\phi(\xi)=\E_{a\in A}\chi(\xi(a))\) for a nontrivial
additive character \(\chi\). By orthogonality
\[
 \sum_{b\in T}\sum_{c\ne0}\phi(cb)
 =|T|\big(q\Prob_{A\times T}(a\perp b)-1\big)\le-|T|/2 .
\]
The forms \(cb\) are distinct. By Parseval and H\"older, the number of additive quadruples
in \(A\) is
\[
 \frac{|A|^4}{q^d}\sum_\xi|\phi(\xi)|^4
 \ge \frac{|A|^4|T|}{16q^{d+3}}\ge |A|^3e^{-O(K)}.
\]
By Balog--Szemer\'edi--Gowers~\cite{RS} some \(A'\subseteq A\)
satisfies \(|A'|\ge e^{-O(K)}|A|\) and \(|A'+A'|\le e^{O(K)}|A'|\), using characteristic two.
Polynomial Freiman--Ruzsa~\cite{GGMT} covers \(A'\) by \(e^{O(K)}\) cosets of a binary subspace
of size at most \(|A'|\). One coset \(W\) therefore satisfies
\[
 |A\cap W|\ge e^{-O(K)}\max\{|A|,|W|\}.
\]

Keep the members of \(V\) avoiding \(\lceil6qg\rceil\) independent uniform draws from \(A\cap W\).
By~\eqref{eq:mix}, at most \(e^{O(K)}q^d/|A|\) hyperplanes meet less than a \(1/(2q)\) fraction
of this set. The expected number of other survivors is at most \(|V|e^{-3g}\). Thus under
uniform sampling from \(W\), with probability at least \(\frac12(|A\cap W|/|W|)^{\lceil6qg\rceil}\)
the sample lies in \(A\) and the size bound holds. Send a translate and binary basis of \(W\) in
\(O(H^2)\) nats and apply Lemma~\ref{lem:menu} to these two tests.
\end{proof}

\begin{proof}[Proof of Proposition~\ref{th:long}]
We count compatible words of length \(k/2\le\ell\le k\). At scale \(dZ\le K\le H\) we allow
\(e^{CqHK}\) descriptions, each giving a domain of at most \(e^{H+CK}\) pairs per position.
A word is admissible if it fits one such description. We fix the families of descriptions
recursively, starting at \(K=H\) with the full domains. The constant \(C\) is absolute.
We shall show that at each step all but \(e^{\ell H}\) admissible compatible words have a
subsequence at the next scale losing only \(O_C(qH)\) positions.

\medskip
\noindent\emph{A scan.}
Given a description, start with all hyperplanes in \(V\). Read the word in order, marking
\((a,b)\) and deleting the members of \(V\) containing \(a\) whenever they number more than
\(|V|/(2q)\). Compatibility ensures \(b\in V\) when read. Thus there are at most
\(1+2q\log Q_d\le4qH\) marks. Fix their locations and values. At an unmarked position \(i\),
put \(v_i=\log|V|\) just before \(i\). By~\eqref{eq:mix} applied dually to \(V\), the two
coordinate domains have sizes at most
\[
 U_i=e^{J-v_i},\qquad V_i=e^{v_i},\qquad J=H+\log4.
\]
Thus the log of the total count, including descriptions and marks, is at most
\begin{equation}\label{eq:scan}
 CqHK+O(k)+4qH\cdot CK+\ell J\le \ell H+6CqHK
\end{equation}
since \(k=o(qHK)\) for fixed \(A_0\).

\medskip
\noindent\emph{Reducing the scale.}
Suppose \(K>dZ\) and put \(L=\max\{K/2,dZ\}\). Group the unmarked positions into consecutive
intervals \(s\le v_i<s+L\), \(s\in L\mathbb Z\), using monotonicity. Within each interval form
blocks of \(m=2\lceil64qL\rceil\) positions and a remainder.

Consider only compatible words with the given description, marked positions and marked values.
Call a block good from the right if fixing the entire suffix after it leaves at least
\(e^{m(J-L)}\) possible block values. Define goodness from the left using the entire prefix. In either direction each bad block saves \(mL\) in~\eqref{eq:scan}
by counting successively from that end. Thus the number of words with more than
\(10CqHK/(mL)=O_C(H/L)\) bad blocks in either direction is at most
\[
 2^k\cdot 2\exp(\ell H+6CqHK-10CqHK)\le e^{\ell H},
\]
where the first two factors specify the bad blocks and direction.

\medskip
\noindent\emph{A sparse pair inside a good block.}
Fix the corresponding prefix or suffix of a good block. We claim there are sets \(A,T\) of
possible points and hyperplanes in the block with
\[
 |A|\ge e^{H-s-10L},\qquad |T|\ge e^{s-8L},\qquad
 \Prob_{A\times T}(a\perp b)\le 1/(2q).
\]
Indeed, start \(T\) with all possible second coordinates in the last half, so \(|T|\le e^{s+L}\)
by nesting of the scan domains. For each first-half point delete its incident members of \(T\).
If \(|T|\) ever drops below \(e^{s-8L}\), each last-half position has at most
\(U_i e^{s-8L}\le e^{J-8L}\) choices by compatibility. Otherwise fewer than \(m/4\) points
can each delete more than a \(1/(2q)\) fraction, since \(m/(8q)\ge16L\). If the claim fails,
at each of the other positions fewer than \(e^{H-s-10L}\) possible points delete so little,
giving at most \(e^{J-9L}\) pairs. Thus the block count is at most
\[
 e^{mJ}\big(e^{-4mL}+2^m e^{-9mL/4}\big)<e^{m(J-L)},
\]
a contradiction.

\medskip
\noindent\emph{The new domains.}
In each interval use the leftmost block good from the right and the rightmost good from the left,
retaining only positions in full blocks strictly between them. If these blocks are missing or out
of order, retain nothing. Every retained hyperplane avoids the first block's \(A\), and every
retained point avoids the last block's \(T\), since the corresponding suffix or prefix was fixed.
All discarded full blocks except the two boundary blocks are bad in at least one direction.
Thus the total loss including marks, boundary blocks and remainders is \(O_C(qH+mH/L)=O_C(qH)\).

Process the intervals in increasing position order for hyperplanes and in reverse order for
points. Set \(t=s\) in the first pass and \(t=H-s\) in the second. In either pass start with the
full domain and \(t_{\rm prev}=H\). At each nonempty retained interval apply
Lemma~\ref{lem:test} (dually for points) at scale \(L\), with \(g=t_{\rm prev}-t+2\), then
update \(t_{\rm prev}\) to \(t\). All subsequent retained coordinates also satisfy this test.
The domain size divided by \(e^t\) is at most \(e^{O(L)}\) plus \(e^{-2}\) times the preceding
ratio, hence is \(e^{O(L)}\). The product domain therefore has size at most \(e^{H+O(L)}\).

Each pass has \(\sum g=O(H)\). Sending the retained positions, interval boundaries and labels,
and test messages costs
\[
 O(k+(H/L)H^2+qHL)=O(qHL)
\]
since \(H/L\le(\log q)/Z\). These data determine the new domains without the old description.
The constants in the cost and domain bounds are independent of \(C,A_0\), so the descriptions
are admissible at scale \(L\) for \(C\) sufficiently large.

\medskip
\noindent\emph{Counting subsequences.}
There are at most \(2Z\) reductions, so choosing \(A_0\) large keeps the length at least \(k/2\).
Every compatible word of length \(k\) then has a subsequence either exceptional at one step or
admissible at \(K=dZ\). In either case there are at most \(e^{\ell(H+d/2)}\) candidates per
length and scale by~\eqref{eq:scan}, taking \(A_0>24C\). In a random list each fixed candidate
occurs with probability at most
\[
 \binom N\ell (Q_d q^{d-1})^{-\ell}\le e^{-\ell(H+d)}
\]
as \(\ell\ge eqH\). A union bound over the scales and lengths proves the proposition.
\end{proof}

\section{Sparse pairs of sets in projective space}\label{sec:pairs}

For construction (i) we need to describe sets carrying most of two measures with few incidences.
The decoder knows their domains (sets containing the supports) and the numerical parameters, while
only the encoder knows the measures.

\begin{proposition}\label{prop:learn}
Let \(q\) be a sufficiently large prime, \(3\le d\le\log q\) and \(D=d+1\). Let \(\mu,\nu\) be
probability measures on the points and hyperplanes of \(\PG(D-1,q)\), supported on \(U,V\),
respectively, with \(\|\mu\|_\infty\le1/m\) and \(\|\nu\|_\infty\le1/n\). Suppose that
\[
  dZ^{200\,000}\le K\le H,\qquad mn\ge q^D e^{-30K},\qquad
  \Prob_{\mu\otimes\nu}(a\perp b)\le Z^{-20}/q.
\]
Put \(g_1=\log(|U|/m)\) and \(g_2=\log(|V|/n)\). There is a description of length
\(O(qK(g_1+g_2+K)Z^{20})\) giving sets \(U'\subseteq U\), \(V'\subseteq V\) such that
\[
  |U'|\le Cq^D/n,\qquad |V'|\le Cq^D/m,\qquad
  \mu(U'),\nu(V')\ge 0.9,
\]
where \(C\) is an absolute constant.
\end{proposition}

The main step uses a coloured Poisson sample to describe one side when it has little mass in small
subspaces. Projection either produces this situation or reduces the dimension. The next lemma turns
the resulting one-sided description into the desired pair.

Throughout this section all dimensions are at most \(D\). We call \(\log(|U|/m)\) the \emph{gap} of
\(U\). In a subroutine we can transmit sizes, sample lengths and rounded parameters for
\(\mathrm{poly}(\log q)\) nats. For instance rounding \(\log m\) down increases the gap by at most
one. For unknown measures, Lemma~\ref{lem:menu} lets us specify samples by their indices whenever
the desired properties are size and mass bounds.

\subsection{Preliminary estimates}

We first give a version of the validation argument of~\cite[Lemma~3.2]{OAI6} for probability
measures.

\begin{lemma}\label{lem:validate}
Let \(K\to\infty\) and let \(\mu,\nu\) be probability measures on opposite sides of \(\PG(j-1,q)\),
\(j\ge2\), with domains \(U,V\), maximum atoms at most \(1/m,1/n\) and gaps \(g_1,g_2\),
respectively. Suppose \(mn\ge q^j e^{-100K}\) and \(\Prob_{\mu\otimes\nu}(a\perp b)=o(1/q)\). Let
\(\rho\) be a probability measure supported on a known set \(W\subseteq U\), with
\(\|\rho\|_\infty\le 1/m_0\) and \(\Prob_{\rho\otimes\nu}(a\perp b)=o(1/q)\). If
\[
  m_0\ge m e^{-O(P)},\qquad \log(|W|/m_0)=O(P),\qquad P\ge K,
\]
then we can describe subsets of \(U,V\) of sizes \(O(q^j/n),O(q^j/m)\) and respective masses at
least \(0.99\), using a message of length \(O(qP(g_1+g_2+K))\).
\end{lemma}
\begin{proof}
Take \(h=\lceil Cq(g_2+K)\rceil\) independent samples from \(\rho\), and let \(V'\) consist of the
elements of \(V\) incident with fewer than \(h/(5q)\) of them. By Markov's inequality,
\(\E\nu(V\setminus V')=o(1)\). By~\eqref{eq:mix}, there are \(O(q^j/m_0)\) elements \(y\) with
\(\rho(y^\perp)<1/(2q)\). They carry \(1-o(1)\) of \(\nu\), giving \(n=O(q^j/m_0)\). By a Chernoff
bound, the expected number of other elements of \(V'\) is at most \(|V|e^{-\Omega(h/q)}=o(n)\) for
sufficiently large \(C\). Thus, with probability at least \(1/2\), \(|V'|=O(q^j/m_0)\) and
\(\nu(V')\ge 0.99\).

A sample of \(h\) independent uniform points of \(W\) has probability at least
\(\frac12(m_0/|W|)^h\) of giving the same two bounds. By Lemma~\ref{lem:menu} we can describe
\(V'\) with message length
\begin{equation}\label{eq:sparse-test}
  O\big(q(g_2+K)(1+\log(|W|/m_0))\big).
\end{equation}
This one-sided estimate applies to any \(\rho,\nu\) as above, independently of \(\mu\).

Now \(|V'|=O(q^j/m_0)\le n e^{O(P)}\). The conditional measure of \(\nu\) on \(V'\) has maximum
atom at most \(1/(0.99n)\) and incidence probability \(o(1/q)\) against \(\mu\). Reversing the
roles in the preceding argument, we obtain \(U'\subseteq U\) of size \(O(q^j/n)\) and mass at least
\(0.99\). A final application from \(\mu\) conditioned on \(U'\) to \(\nu\) gives a subset of \(V\)
of size \(O(q^j/m)\) and mass at least \(0.99\). In all three applications the gap of the sampling
domain is \(O(P)\), so~\eqref{eq:sparse-test} gives the required bound.
\end{proof}

\begin{lemma}\label{lem:flagbase}
Let \(q\) be a sufficiently large prime and suppose \(1\le j\le6100\) and
\(Z^{200\,000}\le K<(\log q)/Z^4\). Let \(S\subseteq U\) and \(T\subseteq V\) be sets on opposite
sides of \(\PG(j-1,q)\) with
\[
  |S||T|\ge q^j e^{-100K},\qquad e(S,T)\le Z^{-15}|S||T|/q,
\]
where \(e(S,T)\) is the number of incidences. We can describe subsets of \(U,V\) of sizes
\(O(q^j/|T|),O(q^j/|S|)\) containing at least \(0.99|S|\) elements of \(S\) and \(0.99|T|\)
elements of \(T\), respectively. The message has length
\[
  O\left(qKZ^6\left(\log\frac{|U|}{|S|}+\log\frac{|V|}{|T|}+K\right)\right).
\]
\end{lemma}
\begin{proof}
For \(j\le 2\) take \(U,V\) themselves. Otherwise, suppose that \(|S|\le|T|\). We apply the proof
of~\cite[Lemma~3.1]{OAI6} in projective dimension \(j-1\), with a change of parameters. In their
notation take \(b=100K\), \(\tau_0=Z^{-15}\) for the bound on \(q\) times the incidence density,
\(\sigma=\log q\), \(K_*=K\) and batch size parameter \(M_0=KZ\). The number of batches, the total
intensity divided by \(q\) and the moment order are, respectively,
\[
  R=2\lceil Z^2/2\rceil,\qquad P=RM_0,\qquad p=2\lceil5000\sigma/P\rceil .
\]
These choices give a description of a set \(W\subseteq U\) such that \(|W\cap S|\ge c|S|\) and
\(|W|\le|S|e^{CP}\), with probability at least \(1/2\) and message length
\[
  O\left(qP\left(\log\frac{|U|}{|S|}+\log\frac{|V|}{|T|}+P\right)\right).
\]

We give the parameter checks for this use of~\cite{OAI6}. For (4.2) there we have
\[
 P=O(KZ^3)=o(\sigma),\quad b+8P\tau_0+\log\sigma=o(M_0),\quad
 R\log(2M_0)=o(P),\quad \log(100p)=o(R).
\]
These also control the exceptional hyperplanes in Lemma~4.3 and give \(pR e^{-cR}=o(1)\) in
Lemma~4.5. In Lemma~4.6, \(pP\ge10000\sigma\) and \(e^{-cP}=o(e^{-8P\tau_0})\), so the likelihood
comparison of Lemma~4.7 gives the displayed cost. For the geometric steps, validation needs only
\(\tau_0=o(1)\). In Proposition~3.4, \(b=O(K_*)\), \(K_*=o(P)\) and \(P=o(\sigma)\) give
contraction at most \(q^{-1/4+o(1)}\), with only bounded changes in sparsity over the fixed number
of projections. In Proposition~3.5 and Lemmas~3.6--3.8 the product loss \(O(\log\sigma)\) is
\(o(K_*)\), both thresholds \(P/100,P/10000\) diverge and \(\log(100p)=o(P)\).

Apply Lemma~\ref{lem:menu} with a trial offering all outputs of one random table. This fixes a
table index at cost \(O(H)\). The uniform law on \(W\cap S\) has incidence probability at most
\(\tau_0/(cq)\) against the uniform law on \(T\). Lemma~\ref{lem:validate} finishes the proof since
\(P=O(KZ^3)\).

Alternatively, Lemma~\ref{lem:flagbase} follows from the sparse pair estimate in~\cite{Davis} with
\(\lambda=\log Z\), since \(Z\le K\le(\log q)/\lambda^{12}\) and \(Z^{-15}\le 1/\lambda\).
\end{proof}

For the remainder of the section let \(K\) be in the range of Proposition~\ref{prop:learn} and put
\begin{equation}\label{eq:sparse-parameters}
  P=KZ^2,\qquad R=4096d,\qquad M=P/R,\qquad g=KZ.
\end{equation}
In particular, \(dZ=o(P)\) and \(\log(2P)=O(Z)\). We first consider a probability measure
\(\alpha\) on the points of \(\PG(j-1,q)\), \(3\le j\le D\), satisfying
\begin{equation}\label{eq:sparse-mass}
  \|\alpha\|_\infty\le 1/u,\qquad q^{1.8}\le u\le q^{j/8},\qquad
  \alpha(W)\le q^{-1/5}\quad\text{if }\dim W\le 2\log_q u+3,
\end{equation}
where \(W\) ranges over subspaces. Put \(B=q^{j-1}/u\) and \(\lambda_F=q\alpha(F)\) for each
hyperplane \(F\). In sums over \(F,F'\) below take distinct hyperplanes with
\(\lambda_F\le3\), and put \(\Theta_{FF'}=q\alpha(F\cap F')\), \(r_*=32d\).

\begin{lemma}\label{lem:pairs}
Under~\eqref{eq:sparse-mass} we have
\[
 \sum_{F'}\Theta_{FF'}^{r_*}\le Be^{O(d)}\quad\text{for each }F,\qquad
 \sum_{F,F'}\Theta_{FF'}^{r_*+1}\le qB^2e^{O(d)}.
\]
Except for at most \(ue^{-g}\) points, every \(x\) satisfies
\[
 \sum_{F\ni x}\min\{9,(\lambda_F-1)^2\}\le Be^{2g},\qquad
 L(x):=\sum_{F,F'\ni x}\Theta_{FF'}^{r_*}\le B^2e^{6g}.
\]
\end{lemma}
\begin{proof}
For fixed \(F\) apply~\eqref{eq:mixw} dually in dimension \(j-1\) to \(\alpha\) restricted to
\(F\). Each hyperplane of \(F\) arises as \(F\cap F'\) in \(q\) ways, so
\[
 \sum_{F'}(\Theta_{FF'}-\lambda_F/q)^2
 \le q^j\sum_{y\in F}\alpha(y)^2\le3B .
\]
Split at \(\Theta_{FF'}=6/q\). Above this threshold use
\(\Theta_{FF'}\le\min\{3,2|\Theta_{FF'}-\lambda_F/q|\}\), and below it use
\(q^{j-1}(6/q)^{r_*}=o(1)\).

Put \(w(G)=\min\{|\lambda_G-1|,(\lambda_G-1)^2\}\) and \(W(x)=\sum_{G\ni x}w(G)\).
By~\eqref{eq:mix}, \(\sum_G(w(G)+w(G)^2)=O(qB)\). Applying~\eqref{eq:mixw} gives
\[
 \sum_x\alpha(x)W(x)^2=O(B^2),\qquad
 3W(x)\le Be^{2g}\quad\text{outside }O(ue^{-4g})\text{ points}.
\]
Since \(\min\{9,(\lambda_G-1)^2\}\le3w(G)\) and
\(\sum_{F,F'}\Theta_{FF'}^{r_*+1}=q\sum_x\alpha(x)L(x)\), it remains to prove
\[
 L(x)\le e^{O(d)}\big(W(x)^2+B^2\big).
\]

Group pairs through \(x\) by the dual line \(\ell\) of hyperplanes containing \(F\cap F'\).
Write \(t=\Theta_{FF'}\), constant on this line. Terms with \(t<q^{-1/10}\) contribute
\(O(q^{2j-4-r_*/10})\) altogether. Otherwise
\(\sum_{G\in\ell}(\lambda_G-1)=qt-1\), since each point off the intersection belongs to one
member. If every \(\alpha(G)<t/8\), even deleting one member leaves positive deviations of total
at least \(qt/2\). Cauchy--Schwarz on deviations below one and linearity above one give
remaining weight \(\gg qt^2\). Thus ordered distinct pairs on this line carry product weight
\(\gg q^2t^4\), covering its contribution of at most \(q(q+1)t^{r_*}\) up to \(e^{O(d)}\).
No ordered pair is shared between lines.

Charge each other line to a member \(G\) with \(\alpha(G)\ge t/8\). Put
\(l=\lceil2\log_q u\rceil\). By~\eqref{eq:sparse-mass}, the probability that \(l\)
independent draws from \(\alpha\) lie in \(G\) and are linearly independent is at least
\((\alpha(G)/2)^l\), since each preceding span has mass at most \(q^{-1/5}\).
An independent tuple lies in at most \(2q^{j-1-l}\) hyperplanes, so over these members
\(\sum_G\alpha(G)^{r_*}\le2^{l+1}q^{j-1-l}\).
Each lies on at most \(2q^{j-3}\) lines of the pencil, giving total contribution
\(e^{O(d)}q^{2j-2-l}\le e^{O(d)}B^2\).
\end{proof}

Take a Poisson sample of intensity \(qP\alpha\), so that the number of occurrences of each point
\(y\) has distribution \(\mathrm{Poisson}(qP\alpha(y))\), independently for distinct points. Write
\(m_0=128d\) and \(z(r)=\log(u/q^r)\). Let \(G_x\) be the event that, after deleting all
occurrences of \(x\), every subspace of dimension \(r\) containing \(x\) with \(z(r)>g\) contains
fewer than \(m_0\) sample points counted with multiplicity.

\begin{lemma}\label{lem:gate}
If \(\alpha\) satisfies~\eqref{eq:sparse-mass}, then \(\sum_x\Prob(G_x^c)\le ue^{-g}\).
\end{lemma}
\begin{proof}
Let \(T_\ell\) count ordered tuples of \(m_0\) distinct occurrences whose locations span an
\(\ell\)-space \(W\), where \(z=z(\ell)>g\). We have \(\ell\le j-2\) and \(q\alpha(W)\le 2e^{-z}\).
At least \(q^{2(j-\ell-1)}/2\) ordered pairs of distinct hyperplanes satisfy
\(W\subseteq F\cap F'\) and \(\lambda_F\le3\). Indeed a random hyperplane through \(W\) contains
each outside point with probability at most \(1/q\), so \(\E\lambda_F\le1+2e^{-z}\). At least half
qualify as first members.

By Poisson factorial moments, tuples have product intensity \((qP\alpha)^{\otimes m_0}\).
For each pair choose basis positions in at most \(2^{m_0}\) ways. Each basis entry has intensity
at most \(3P\) in \(F\), and each remaining entry has intensity at most
\(P\min\{2e^{-z},\Theta_{FF'}\}\) in the span. Double counting and Lemma~\ref{lem:pairs} give
\begin{align*}
 \tfrac12 q^{2(j-\ell-1)}\E T_\ell
 &\le (CP)^{m_0}\sum_{F,F'}\min\{2e^{-z},\Theta_{FF'}\}^{m_0-\ell}\\
 &\le qB^2(C'P)^{m_0}e^{-(m_0-\ell-r_*-1)z}.
\end{align*}
As \(B/q^{j-\ell-1}=e^{-z}\) and \(\log(2P)=O(Z)=o(z)\), we get \(\E T_\ell\le q e^{-80dz}\).

If \(G_x\) fails, a violating subspace contains such a tuple and \(x\). For \(x\in W\) there are at
most \(2q^{\ell-1}=2ue^{-z}/q\) possible centres per tuple. For \(x\notin W\) the subspace has
dimension at least \(\ell+1\), forcing \(z>g+ \log q\). In this case even counting all \(2q^{j-1}\)
possible centres costs at most \(2q^j e^{-80dz}\) in expectation for this rank. Either
contribution is at most \(u e^{-3g}\). Summing over \(\ell\le d\) proves the lemma.
\end{proof}

\subsection{Moments of the sampling statistic}

Write \(N_F\) for the number of sample points on \(F\), counted with multiplicity. Colour each
occurrence independently and uniformly with one of \(R\) colours. If \(N_{F,b}\) counts the
occurrences of colour \(b\) on \(F\), put
\begin{equation}\label{eq:batch}
  W_F=\prod_{b=1}^R(2^{-N_{F,b}}-e^{-M/2}).
\end{equation}
By expanding the product we see that, conditional on the uncoloured sample, \(\E W_F=f(N_F)\),
where
\[
  f(n)=2^{-n}\sum_{i=0}^R\binom Ri(-e^{-M/2})^i(1+i/R)^n.
\]

\begin{lemma}\label{lem:score}
For all sufficiently large \(q\), \(|f(n)|\le1\) and
\[
  2^{-n-1}\le f(n)\le 2^{1-n}\quad(0\le n\le P/8),\qquad
  |f(n)|\le e^{-0.06P}\quad(n>P/8).
\]
\end{lemma}
\begin{proof}
The product in~\eqref{eq:batch} has absolute value at most one. For \(0\le n\le P/8\), the bound
\((1+i/R)^n\le e^{i M/8}\) gives
\[
  |2^nf(n)-1|\le (1+e^{-3M/8})^R-1=o(1)
\]
since \(M/Z\to\infty\) and \(\log R=O(Z)\). For \(n>P/8\), each term in the defining sum for
\(f(n)\), including the factor \(2^{-n}\), is nonincreasing in absolute value. Evaluating the
absolute sum at \(P/8\) gives at most \(2^{-P/8}(1+e^{-3M/8})^R\le e^{-0.06P}\).
\end{proof}

Call a hyperplane \(F\) \emph{typical} if \(0.9\le\lambda_F\le1.1\). Call a point \(x\)
\emph{regular} if the local bounds in Lemma~\ref{lem:pairs} hold. For such a point
let \(\mathcal T\) denote the set of typical hyperplanes through \(x\).

\begin{lemma}\label{lem:flagmoment}
Suppose \(\alpha\) satisfies~\eqref{eq:sparse-mass} and \(B\ge e^{2P}\). For regular \(x\) put
\(Y_x=\sum_{F\in\mathcal T}f(N_F)\) and \(t_*=B e^{-10^{-4}P}\). Conditional on \(x\) being absent,
\[
 \Prob(G_x,\ Y_x>t_*)\le e^{-0.1P},\qquad
 \Prob(G_x,\ Y_x<-t_*)\le q^{-2j}.
\]
\end{lemma}
\begin{proof}
Under the conditioning the sample has intensity \(qP\alpha'\), where \(\alpha'\) is obtained from
\(\alpha\) by deleting the atom at \(x\) without renormalisation. Put
\[
  \delta_F=q\alpha'(F)-1,\qquad
  \theta_{FF'}=q\alpha'(F\cap F')\quad (F\ne F').
\]
Since \(q\alpha(x)\le q^{-0.8}\), we have \(|\delta_F|\le 0.2\) on \(\mathcal T\). By regularity
and \(q^j/u^2\le B\),
\[
  \sum_{F\in\mathcal T}|\delta_F|^{R/2}\le\sum_{F\in\mathcal T}\delta_F^2\le Be^{o(P)}.
\]
Let \(p\) be the least even integer at least \(10^4j\log q/P\), so \(p\le\log q\) and
\(R\log(2pPR)=o(P)\). Join distinct members of \(\mathcal T\) if
\(\theta_{FF'}>h_*=(\log q)^{-20}\). There are at most
\(h_*^{-r_*}L(x)\le B^2e^{o(P)}\) edges since \(\theta_{FF'}\le\Theta_{FF'}\).

Let \(\mathcal H\) be the set remaining after deleting vertices of degree greater than
\(Be^{-0.01P}\). At most \(Be^{0.01P+o(P)}\) vertices are deleted. For an ordered tuple
\(\mathbf F\in\mathcal H^{p/2}\), mark each occurrence lying on two distinct nonadjacent members.
Let \(J(\mathbf F)\) indicate that each subspace defining \(G_x\) has fewer than \(m_0\) marked
occurrences. We claim
\begin{equation}\label{eq:flagmom}
  \E\left[\left(
  \sum_{\mathbf F\in\mathcal H^{p/2}} J(\mathbf F)
  \prod_{F\text{ in }\mathbf F} W_F
  \right)^2\right] \le B^p e^{-0.002pP}.
\end{equation}
On \(G_x\) the square equals \((\sum_{F\in\mathcal H}W_F)^p\). By conditional Jensen's inequality
given the uncoloured sample and then Markov's inequality,~\eqref{eq:flagmom} gives
\[
 \Prob\left(G_x,\ \left|\sum_{F\in\mathcal H}f(N_F)\right|>t_*/2\right)
 \le e^{-0.001pP}\le q^{-3j}.
\]
The deleted scores sum to at least \(-Be^{-0.04P}\) by Lemma~\ref{lem:score}. Their expected
absolute sum is at most \(Be^{-0.3P}\), since for each \(F\in\mathcal T\),
\[
 \E |f(N_F)|\le \E|W_F|
 \le (e^{-0.4M}+e^{-M/2})^R .
\]
Another application of Markov's inequality proves both assertions.

\medskip
\noindent\emph{Conditional expectations.}
Fix a \(p\)-tuple in the expansion. Consider the components of the graph on its distinct members. A
\emph{singleton} accounts for exactly one position, so repeated members are excluded. Expose all
coloured counts at \emph{external} points, those lying in at least two components. They are
independent Poisson variables with means \(qM\alpha'(y)\). Internal counts are independent across
components.

The indicators do not involve internal counts of singletons. Integrate those counts with their
signs before taking absolute values. We can then replace the indicators by the weaker requirement
that in each half of the tuple, every subspace defining \(G_x\) contains fewer than \(m_0\)
occurrences on two or more singletons of that half. Such occurrences are marked and external.

For each member \(F\), let \(s_F\) be \(q\) times the \(\alpha'\)-mass of its internal points. Then
\(s_F\ge0.8-ph_*\ge0.79\). For each colour the conditional expectation of
\(|2^{-N_{F,b}}-e^{-M/2}|\) is at most \(e^{-Ms_F/2}+e^{-M/2}\le2e^{-0.395M}\). Using this on one
member of a nonsingleton component and \(|W_{F'}|\le1\) elsewhere gives a factor at most
\(e^{-0.38P}\) by independence across colours.

For a singleton \(F\), let \(\theta_F\) be the maximum of \(\theta_{FF'}\) over other distinct
members of the tuple, or zero if there is none. In a colour with no external occurrence on \(F\),
the absolute value of the conditional expectation of \(2^{-N_{F,b}}-e^{-M/2}\) is
\[
  |e^{-Ms_F/2}-e^{-M/2}|\le M e^{-0.395M}(|\delta_F|+p\theta_F).
\]
Let \(\mathcal B_F\) be the event that at least \(R/2\) colours occur at external points of \(F\).
Since \(|\delta_F|+p\theta_F<1\) and \(R\log(2M)=o(P)\), the absolute value of the conditional
expectation of \(W_F\) is at most
\begin{equation}\label{eq:flagunit}
  e^{-0.35P}\left(|\delta_F|^{R/2}+(p\theta_F)^{R/2}+\ind_{\mathcal B_F}\right).
\end{equation}

\medskip
\noindent\emph{Summing over the hyperplanes.}
Expand~\eqref{eq:flagunit} over the singletons, keeping the factor \(e^{-0.35P}\) per singleton.
Divide all sums by \(B\) per position. There are \(p^{O(p)}=e^{o(pP)}\) choices of repetitions,
components, spanning trees and terms in the expansion.

In each component with an edge, the first tree edge costs at most \(e^{o(P)}\) by the edge count.
Each new vertex costs at most \(e^{-0.01P}\) by the degree bound. In a component consisting of one
repeated member the first two positions cost at most \(2q^{j-2}/B^2\le2\). Every further repetition
costs \(1/B\le e^{-2P}\).

Summing the first term in~\eqref{eq:flagunit} costs \(e^{o(P)}\) by regularity. For a remaining
singleton using the second term choose a position attaining \(\theta_F=\theta_{FF'}\).
Since \(p\theta_F\le\sqrt{\theta_F}\), the term is at most \(\Theta_{FF'}^{r_*}\).
If \(F'\) is fixed, sum over \(F\) by the fixed-member estimate of Lemma~\ref{lem:pairs}.
Otherwise sum over both by the bound on \(L(x)\), dropping the other singleton's chosen term,
which is at most one. In both cases the normalised cost is \(e^{o(P)}\).

\medskip
\noindent\emph{Counting shared occurrences in two opposite orders.}
Suppose \(h>0\) singletons still require \(\mathcal B_F\). We show that the normalised sum of
their joint probabilities, subject to the restriction on external counts, is \(e^{o(hP)}\) or
less. A \emph{hit} is an external point and a colour with positive count there. Each of these
singletons has at least \(R/2\) distinct hits.

For each hit on at least two of the \(h\) singletons, list just those singletons containing it.
For a hit on only one, list that singleton and one previously fixed hyperplane containing the hit,
which exists by externality. Order the hyperplanes by their first position in the tuple.
Each remaining singleton \(i\) has at least \(R/6\) hits with the same role in their lists,
either first, last or intermediate. Choose \(b=R/8\) such hits. If their points together with \(x\) span a space of codimension \(a_i\), put
\[
 z_i=(a_i-1)\log q-\log B=\log(u/q^{j-a_i}).
\]
At an intermediate singleton every chosen hit lies on at least three of the \(h\) singletons,
hence on two in one half of the tuple. Thus \(z_i\le g\), since otherwise the span contains fewer
than \(2m_0<b\) such hits by the restriction on external counts. Reversing the order exchanges
first and last while preserving the chosen hits and codimensions. We may therefore assume
\[
 \sum_{i\ {\rm last}}z_i-\sum_{i\ {\rm first}}z_i\le0.
\]

Assign each distinct chosen hit to the first hyperplane on its list. To specify a pattern it
suffices to record the roles, codimensions, coincidences among the \(hb\) choices, and the owner
of each distinct hit. There are \((CpR(j+1))^{O(hR)}=e^{o(hP)}\) possibilities, including
the choice of order. Merge coincident choices. For fixed locations and colours, independence
bounds the probability by the product of the Poisson means, one factor per distinct hit.
We sum this product in the chosen order, selecting each hyperplane and then its assigned hits.
In this upper bound we may relax distinctness while keeping the prescribed ranks.
An unrestricted hit on \(F\) costs \(qP\alpha'(F)\le2P\), so all such factors together cost
\(e^{o(hP)}\).

When a singleton is last or intermediate, its \(b\) chosen hits are already specified.
At most \(Q_{a_i}\le2q^{a_i-1}\) hyperplanes contain their span with \(x\), for a normalised factor at
most \(2e^{z_i}\). When it is first, all \(b\) hits are assigned to it. We claim that
summing over its hyperplane and these hits costs at most \(e^{-z_i+o(P)}\) after normalisation.
Indeed, writing \(a=a_i\), each tuple with \(a\ge2\) lies on at least \(q^{a-1}\) other hyperplanes
through \(x\). Double counting bounds the normalised sum by
\[
 \frac{P^b}{Bq^{a-1}}\sum_{F\in\mathcal T}
  \sum_{\substack{F'\ni x\\F'\ne F}}\theta_{FF'}^b
 \le Bq^{-(a-1)}e^{o(P)}=e^{-z_i+o(P)}.
\]
Here the double sum is at most \(2^bL(x)\), since \(b>r_*\).
For \(a=1\) the same estimate follows from \(|\mathcal T|\le2q^{j-2}\le2B^2\).
All bounds are uniform in earlier choices. By the choice of order the first and last
roles together cost at most \(e^{o(hP)}\), and the intermediate ones cost at most \((2e^g)^h=e^{o(hP)}\).

Each singleton contributes the factor \(e^{-0.35P}\) in~\eqref{eq:flagunit}. For every other
component the first two positions together contribute at most \(e^{-0.38P+o(P)}\) and each
additional position contributes at most \(e^{-0.01P}\). The number of patterns is \(e^{o(pP)}\),
which proves~\eqref{eq:flagmom} and hence the lemma.
\end{proof}

\begin{lemma}\label{lem:sparse-sample}
Suppose \(\alpha\) satisfies~\eqref{eq:sparse-mass}, \(B\ge e^{2P}\) and \(\gamma\) is a
probability measure on the hyperplanes with \(\|\gamma\|_\infty\le1/v\). Suppose also that
\[
  uv\ge q^je^{-100K},\qquad \Prob_{\alpha\otimes\gamma}(a\perp b)\le Z^{-10}/q.
\]
If \(\alpha\) is supported on a known domain \(U\), we can describe a subset of \(U\) of size at
most \(u e^{O(P)}\) and \(\alpha\)-mass at least \(0.9\), with message length
\(O(qP(1+\log(|U|/u)))\).
\end{lemma}
\begin{proof}
The \(O(qB)\) atypical hyperplanes carry total \(\lambda_G\)-weight \(O(qB)\) by~\eqref{eq:mix} and
Cauchy--Schwarz. On these hyperplanes set \(v_G=\max\{f(N_G),0\}\), and put \(v_G=0\) elsewhere.
Write \(z=\sum_G v_G\) and \(z_x=\sum_{G\ni x}v_G\). With probability at least \(e^{-O(K)}\) we
have
\begin{equation}\label{eq:sparse-exception}
  z\ge qB e^{-O(K)},\qquad \sum_G\lambda_G v_G\le 0.001z.
\end{equation}
Indeed at least half the \(\gamma\)-mass, hence at least \(v/2\ge qBe^{-100K}/2\) hyperplanes,
satisfy \(\lambda_G\le2Z^{-10}\). Each has probability at least \(1/2\) of \(N_G\le4PZ^{-10}\),
giving \(v_G\ge2^{-1-4PZ^{-10}}\) by Lemma~\ref{lem:score}. Thus \(\E z\ge qBe^{-O(K)}\), and
\(z\le CqB\) implies \(\Prob(z\ge\E z/2)\ge e^{-O(K)}\). For \(\lambda_G\ge10^{-4}\), on the other
hand, \(\E v_G\le e^{-\Omega(P)}\) by the same lemma and a Chernoff bound at \(N_G=10^{-5}P\).
Markov's inequality bounds their total contribution to \(\sum_G\lambda_Gv_G\) by
\(qBe^{-\Omega(P)}\) except with probability \(e^{-\Omega(P)}\),
proving~\eqref{eq:sparse-exception} since \(K=o(P)\).

On this event, \(\sum_x\alpha(x)z_x\le 0.001z/q\), so \(z_x\le 0.1z/q\) on a set of \(\alpha\)-mass
at least \(0.99\). On the other hand, \(\sum_G v_G^2\le z\), so by~\eqref{eq:mixw} all but
\(O(q^j/z)\le u e^{O(K)}\) points have \(z_x\ge 0.8z/q\). For a regular \(x\) the number of
atypical hyperplanes through \(x\) is at most \(100Be^{2g}\). Thus Lemma~\ref{lem:score} gives
\[
  \left|\sum_{G\ni x} f(N_G)-Y_x-z_x\right|\le B e^{-0.05P}.
\]

Consider retaining all sampled points and all \(x\in U\) with
\(\sum_{G\ni x} f(N_G)<z/(2q)\).
There are at most \(ue^{-g}\) irregular points. By Lemma~\ref{lem:gate} and Markov, at most
\(ue^{-g/2}\) points fail \(G_x\) except with probability \(e^{-g/2}\). Both sets have negligible
\(\alpha\)-mass. Among the remaining unsampled points Lemma~\ref{lem:flagmoment} and a union bound
give \(Y_x\ge-t_*\) everywhere except with probability at most \(2q^{j-1}q^{-2j}=e^{-\Omega(P)}\).
Among those points the expected \(\alpha\)-mass with \(Y_x>t_*\) is at most \(e^{-0.1P}\). The
sample length exceeds \(2qP\) with probability \(e^{-\Omega(qP)}\).

Hence with probability \(e^{-O(K)}\) all the preceding bounds and~\eqref{eq:sparse-exception} hold
with the last exceptional mass at most \(0.01\), since \(K=o(g)\). As \(t_*=o(z/q)\), the retained
set has mass at least \(0.9\) and size \(O(qP+u e^{O(K)})\le u e^{O(P)}\).

Given the sample, the decoder needs only the set size, costing \(O(H)\) nats. Start with the
sampled points and fill to that size in increasing score order. With the same Poisson length but
locations uniform on \(U\), the probability that some size works is at least
\(e^{-O(K)}(u/|U|)^{2qP}\). Lemma~\ref{lem:menu} applied to the family of all such initial segments
gives the desired cost.
\end{proof}

\subsection{Projection and lifting}

\begin{proof}[Proof of Proposition~\ref{prop:learn}]
We first reduce to uniform measures on sets \(S\subseteq U\) and \(T\subseteq V\) satisfying
\begin{equation}\label{eq:sparse-root}
  |S||T|\ge q^D e^{-35K},\qquad \frac{e(S,T)}{|S||T|}\le 10Z^{-20}/q.
\end{equation}
It will suffice to describe sets of sizes \(O(q^D/|T|)\) and \(O(q^D/|S|)\) containing at least a
\(0.99\) fraction of \(S\) and \(T\), respectively, within the stated length bound with \(m,n\)
replaced by \(|S|,|T|\).

On each side discard elements with incidence probability greater than \(Z^{-12}/q\) against the
opposite law, losing at most \(Z^{-8}\) mass, and renormalise. Each resulting law is a convex
combination of uniform laws on sets
of size \(\max\{1,\lfloor m/2\rfloor\}\) or \(\max\{1,\lfloor n/2\rfloor\}\), respectively.
Indeed, scaling by this size gives a vector in the unit cube with integer sum. Its slice has
only binary vertices, as two fractional coordinates admit opposite perturbations.
By averaging, some pair \(S,T\) satisfies~\eqref{eq:sparse-root},
with \(|S|\ge m/4\), \(|T|\ge n/4\). Thus the gaps increase by at most \(\log4\). The set obtained
for \(S\) has size \(O(q^D/|T|)\le me^{O(K)}\). Its intersection with \(S\) supports a uniform law
satisfying Lemma~\ref{lem:validate} with \(P=K\), proving the reduction.

\medskip
\noindent\emph{The recursive step.}
We keep \(K\) fixed and put \(h=2+\lceil1000P/\log q\rceil\), where \(P=KZ^2\) as
in~\eqref{eq:sparse-parameters}. In a recursive application write \(J\) for the dimension, \(S,T\)
for the two sets and \(U,V\) for their domains. After interchanging sides if necessary, put
\[
  a=\log_q|S|\le b=\log_q|T|,\qquad g_1=\log(|U|/|S|),\qquad g_2=\log(|V|/|T|).
\]
We shall maintain the bounds
\begin{equation}\label{eq:sparse-rec}
  |S||T|\ge q^Je^{-50K},\qquad \frac{e(S,T)}{|S||T|}\le \tau/q,\qquad \tau\le Z^{-16},
\end{equation}
as verified below. By~\eqref{eq:mix} and the bound on \(|V|\),
\[
  J-50K/\log q\le a+b\le J+O(1/\log q),\qquad
  g_2\le(a-1)\log q+50K+O(1).
\]
At each step the required sizes are \(O(q^J/|T|)\) and \(O(q^J/|S|)\) with the same absolute
constants, and the required fraction on each side is \(0.99\).

For \(J\le2\) take the full domains. If \(a\le1000h\) and \(K\ge(\log q)/Z^4\), then
\(g_2=O(h\log q+K)=O(KZ^4)\). Apply Lemma~\ref{lem:validate} with the uniform measure on \(T\)
supported on \(V\) as the source and with parameter \(KZ^4\) in place of \(P\). If \(J\le6100\) and
\(K<(\log q)/Z^4\), apply Lemma~\ref{lem:flagbase}. Thus in the remaining cases either \(a>1000h\)
or
\[
  a\le1000h,\qquad K<(\log q)/Z^4,\qquad h=3,\qquad J>6100.
\]

\medskip
\noindent\emph{Random projections.}
Project one side from a uniform \(c\)-dimensional centre and cut the other side by its annihilator,
giving dimension \(J'=J-c\ge3\). We use three estimates.

A cut retains each point with probability \(Q_{J'}/Q_J=(1+O(q^{-J'}))q^{-c}\le q^{-c}\), with
nonpositive pairwise covariances by transitivity on ordered pairs. Thus a set of size \(N\) with
\(Nq^{-c}\ge q^{0.8}\) retains \((1\pm Z^{-3})Nq^{-c}\) elements by Chebyshev, and its domain
retains at most \(Z^4\) times its expected size by Markov, together except with probability
\(O(Z^{-4})\).

A given point lies in the centre with probability at most \(2q^{-J'}\). Two points collide only if
their line meets it, with probability at most \(C_1 q^{1-J'}\). Thus a set of size at most
\(q^{J'-3/2}\) loses at most a fraction \(Z^{-3}\) under projection except with probability
\(O(Z^{-4})\).

Incidence is preserved off the centre, so the expected incidence count is at most \(q^{-c}\) times
the old count. With probability at least \(1/(Z+1)\) the count is at most \(1+1/Z\) times this
bound. Choose a centre meeting all these requirements and any further ones failing with probability
\(O(Z^{-4})\), and send its basis. Density grows by at most a factor \(1+2/Z\), and the product of
the sizes divided by \(q^{\mathrm{dimension}}\) decreases by a factor at most \(1+O(Z^{-3})\).

\medskip
\noindent\emph{Successive projections of \(S\).}
At the current step put
\[
  W=\max\{4h,\lfloor a/250\rfloor\},\qquad
  r=\max\{1,\lceil g_1/((W-h)\log q)\rceil\}.
\]
Take \(w_0=h+\max\{1,\lceil g_1/(r\log q)\rceil\}\) and set
\[
  w=w_0+b-\lfloor b\rfloor,\qquad c=b-w,\qquad J'=J-c=a+w+O(K/\log q).
\]
Thus \(h+1\le w_0\le W\) and \(r(w_0-h)\log q\ge g_1\).
If \(a>1000h\) then \(w\le a/250+1<b\). Otherwise \(b>3000\) and \(w<13\).
In both cases \(c\ge1\) and \(|J'-a-w|\le h/100\), so \(|S|\le q^{J'-3/2}\).
We make \(r\) projections to this dimension.

Start with \(U_0=U\) and the set \(S_0\) of points of \(S\) incident with at most
\((1+1/Z)\tau |T|/q\) members of \(T\), so \(|S_0|\ge|S|/(Z+1)\). At each step project the current
\(S_0,U_0\) and cut the original \(T,V\), obtaining \(S',U'\) and \(T',V'\) with
\[
 |T'|=(1\pm Z^{-3})q^w,\qquad |S'|\ge(1-Z^{-3})|S_0|.
\]
Require that at most \(Z^{-3}|S_0|\) points lie in fibres of \(U_0\) larger than
\(B_0=1+C_1 Z^8|U_0|q^{1-J'}\).
This fails with probability at most \(Z^{-5}\) by Markov applied to the total collisions of \(S_0\)
with \(U_0\).

We show below how to describe a subset of \(U'\) of size at most \(M_0=|S|e^{100K}\) covering
\(0.9|S'|\) or more points of \(S'\). Replace \(U_0\) by the preimage of this subset restricted to
fibres of size at most \(B_0\), and intersect \(S_0\) with the new domain. At least \(0.8|S_0|\)
points survive. The new size is at most
\[
 M_0 B_0\le M_0+|U_0|e^{-(w-1)\log q+150K+O(\log Z)}
 \le M_0+|U_0|q^{-(w_0-h)}
\]
since \((h-1)\log q\ge\log q+1000P\). After \(r\) steps the domain has size at most \(3M_0\) by
summing the geometric series and using \(|U|q^{-r(w_0-h)}\le|S|\). Since \(r=O(J)\), at least
\(|S|e^{-O(J+\log Z)}\) points of the original \(S_0\) remain. Their uniform law satisfies
Lemma~\ref{lem:validate} with parameter \(K\), giving both required sets with absolute constants
independent of the recursion depth.

\medskip
\noindent\emph{The projected pair.}
When \(a\le1000h\) we have \(J'\le3014\) and \(K<(\log q)/Z^4\).
Lemma~\ref{lem:flagbase} gives the required subset of \(U'\). Otherwise \(a>1000h\) and
\(w+1<J'/8\).

Greedily remove from \(T'\) all remaining points in any subspace of dimension at most
\(\lceil2w+4\rceil\) containing at least \(q^{-0.21}|T'|\) of them. There are two cases.

\emph{At least \(|T'|/Z\) points remain.}
Let \(T_1\) be this remainder and \(u=|T_1|\). Its uniform law satisfies~\eqref{eq:sparse-mass},
since \(q^{1.8}\le u\le q^{J'/8}\), \(2\log_q u+3\le\lceil2w+4\rceil\) and
\(Zq^{-0.21}\le q^{-1/5}\). Also \(q^{J'-1}/u\ge q^{a/2}\ge e^{2P}\).
Against the uniform law on \(S'\) the incidence probability is at most \(Z^{-15}/q\)
and \(u|S'|\ge q^{J'}e^{-50K}/Z\) by~\eqref{eq:sparse-rec}.
Lemma~\ref{lem:sparse-sample} therefore describes a subset of \(V'\)
of size \(u e^{O(P)}\) covering at least \(0.9u\) points of \(T_1\).
Their uniform law still has incidence probability \(o(1/q)\) against \(S'\), so use it as the
source in~\eqref{eq:sparse-test}.

\emph{Fewer than \(|T'|/Z\) points remain.}
Let \(T_1\) be the removed set. Send bases of the at most \(q^{0.21}\) subspaces used.
Their union intersected with \(V'\) gives a domain \(V_1\) for \(T_1\) of size at most
\(q^{2w+5}\). Recurse directly on \(S',T_1\) in \(U',V_1\) in dimension \(J'\).

In both cases the resulting subset of \(U'\) covers at least \(0.99|S'|\) points of \(S'\)
and has size
\[
 O(q^{J'}/|T_1|)\le O(Z|S|e^{50K})\le M_0
\]
by~\eqref{eq:sparse-rec} for \(S',T'\).

\medskip
\noindent\emph{Depth and length of the description.}
Recursion requires \(a>1000h\), so \(J'\le1.01a\le0.6J\) and the child's smaller logarithmic
size is at most \(w+o(1)\le a/2\). Hence the depth is \(O(\log D)=O(Z)\).
Each level loses \(O(J+\log Z)\) in \(\log(|S||T|/q^J)\), including the loss in \(\log|S_0|\)
over all \(r=O(J)\) projections. Since every retained point of \(S_0\) satisfies the original
incidence bound against \(T\) and a recursive call keeps \(1-1/Z\) or more of \(T'\), the
density multiplier per level is at most \((1+2/Z)^3\), independently of \(r\).
The total logarithmic loss is \(O(D+Z\log Z)=o(K)\) and the density multiplier is \(O(1)\).
Together with~\eqref{eq:sparse-root} these verify~\eqref{eq:sparse-rec} at every recursive node
and for every projected pair \(S',T'\).

Put \(G=\max\{g_1,g_2,Z^2K\}\) at each node. Since \(|U'|\le\min\{|U|,2q^{J'-1}\}\),
\(|V'|\le Z^4|V|q^{-c}\) and \(|V_1|\le q^{2w+5}\), the two projected gaps are bounded by
\(\min(g_1,w\log q)+O(K)\) and \(g_2+O(K)\), and each child's parameter satisfies
\[
 G_v\le\min\{G+O(K),(w+O(h))\log q\}.
\]
For \(r=1\) this gives \(\sum_vG_v\le(1+O(Z^{-2}))G\). Otherwise
\(g_1/(r\log q)>(W-h)/2\), so
\[
 \sum_vG_v\le r(w+O(h))\log q\le g_1+O(rh\log q)\le(1+O(h/a))G.
\]
These factors have bounded product on every path, since \(h/a\) decreases geometrically
backwards along the ancestors. Distributing unit mass down the tree in proportion to the
children's \(G_v\) gives \(\sum_v G_v=O(G_{\rm root})\) in each generation.

The final validation and all terminal cases cost \(O(qKZ^6 G)\) per node by
Lemmas~\ref{lem:validate} and~\ref{lem:flagbase}. In each projection, sampling from \(V'\) has gap
at most \(g_2+O(K)\). The test~\eqref{eq:sparse-test} uses a source of gap \(O(P)\) and a target of
gap at most \(\min(g_1,w\log q)+O(K)\). Thus, including the bounded-dimensional case and the
subspace bases, the cost at a node excluding its children is
\[
 O\left(qKZ^6\big[G+r\big(\min(g_1,w\log q)+g_2+K\big)\big]\right)
 =O(qKZ^6 G).
\]
For \(r\ge2\) this uses \(rw\log q=O(g_1)\) and \(g_2+K=O(a\log q+K)=O(w\log q)\). Summing over
\(O(Z)\) generations and using \(G_{\rm root}\le Z^2(g_1+g_2+K)\) gives \(O(qKZ^9(g_1+g_2+K))\), as
required.
\end{proof}

\section{The independence number in the flag construction}\label{sec:flags}

Let \(q\) be a sufficiently large prime, let \(3\le d\le\log q\) and put \(D=d+1\). Recall that
\(H=d\log q\) and \(Z=\log\log q\). In construction (i) of Section~\ref{sec:two}, take
\[
  N=\lfloor q^d H e^{-A_0d}\rfloor,\qquad k=\lceil qH Z^{A_0}\rceil,
\]
where \(A_0\ge10^6\) is an absolute constant to be chosen at the end. In particular,
\(qH Z^{10^6}\le k\le qH\log q\) for sufficiently large \(q\).

We call an incident point--hyperplane pair a flag. Two flags \((a,b),(c,y)\) in this order are in
\emph{conflict} if \(a\perp y\) and \(c\not\perp b\). In the graph on \(N\) independent uniform
flags, two positions are adjacent precisely when their flags, taken in order, are in conflict. Call
a sequence of flags \emph{consistent} if it contains no such pair. Reversing a consistent sequence
and interchanging its two coordinates preserves consistency.

As in~\cite[Sections~5--6]{OAI6}, we consider the conditional laws of the flags of a consistent
sequence. A history is a discrete random variable. At a fixed value \(h\) of the history, a domain
for a position is a set containing the support of its conditional law. Write \(\Ent_h\) and
\(\MI_h\) for entropy and mutual information under this conditional law.

We first reduce most domains by revealing a few flags. We then group positions by the
sizes of the fibres over their first coordinates. After a second exposure, independent
draws from any two groups rarely conflict. This lets us describe one small set covering
most flags and iterate with this set as the new domain.

Let \(R=M-p\mathbf 1\mathbf 1^{\mathsf T}\), where \(M\) is the incidence matrix in dimension \(D\)
and \(p=Q_d/Q_D\). For point and hyperplane sets \(U,V\), put \(\lambda=|U||V|/q^D\).
Since \(\|R\|_{\op}=q^{(d-1)/2}\), we have
\begin{equation}\label{eq:strip-product}
 \#\{\text{flags in }U\times V\}
 \le p|U||V|+q^{(d-1)/2}\sqrt{|U||V|}
 \le e^H(\lambda+\sqrt\lambda).
\end{equation}
For a flag law \(P\) put \(L_P(c,y)=\E_{(a,b)\sim P}R_{ay}R_{cb}\). Extending
\(P\) by zero off the flags, this map is, up to permutations, the tensor product of \(R\) and
\(R^{\mathsf T}\). Thus
\begin{equation}\label{eq:scan-cov}
  \|L_P\|_2\le q^{d-1}\|P\|_2,\qquad
  |\langle L_P,Q\rangle|\le q^{d-1}\|P\|_2\|Q\|_2
\end{equation}
for any other law \(Q\), with Euclidean norms on the atom probabilities.

\subsection{Exposing flags and grouping positions}

\begin{lemma}\label{lem:scan}
Let \(F=(F_1,\ldots,F_\ell)\) be a random consistent sequence of \(\ell\le k\) flags and suppose
that a history \(\mathcal A\) specifies for each position a domain of size at most
\(e^{H+\Delta_0}\), where \(0\le\Delta_0\le H\). Put
\[
  \Delta_*=1000\big(\log(d+1)+\log Z\big).
\]
There is an adaptive procedure which asks binary questions and reveals the flags at certain
positions, which we mark. The expected numbers of questions and marks are \(O(k\log(2+\Delta_0))\)
and \(O(qHZ^2)\), respectively. The initial history and the answers, including the revealed flags,
determine a domain of size at most \(e^{H+2\Delta_*}\) for each unmarked position. In particular,
\begin{equation}\label{eq:terminal}
  \Ent(F\mid\mathcal A)\le \ell H+O\big(k(\Delta_*+\log(2+\Delta_0))+qHZ^2\Delta_0\big).
\end{equation}
\end{lemma}
\begin{proof}
Run rounds with \(\Delta=\Delta_0,\Delta_0/2,\dots\) as long as \(\Delta\ge\Delta_*\). At the start
of each round all unmarked positions are active, with domains of size at most \(e^{H+2\Delta}\). A
position leaves the round when marked permanently or given a domain of size at most
\(e^{H+\Delta}\).

Let \(m\) be the number of active positions and \(p_i\) their current conditional laws. When
\(m\le qH\), mark and reveal them all. Otherwise call \(f\) \emph{diffuse} at \(i\) if
\(p_i(f)\le e^{-H-\Delta}\). If the nondiffuse flags have mass at least \(1/2\) at some \(i\), ask
whether \(F_i\) is nondiffuse. A positive answer removes \(i\) from the round by the size bound, so
these questions cost at most \(2k\) in expectation per round.

Suppose now that diffuse flags have mass at least \(1/2\) everywhere. For \(i<j\) let
\(\gamma_{ij}=\gamma_{ji}\) be the probability that independent draws from \(p_i,p_j\) are both
diffuse and in conflict. We claim
\begin{equation}\label{eq:scan-pairs}
  \sum_{i<j}\gamma_{ij}\gg m^2\Delta/(qH).
\end{equation}
At each position let \(v(a)\) be the diffuse mass over \(a\). Discard \(v(a)<e^{-2H}\), losing at
most \(2e^{-H}\), and group the rest by the interval of the regular grid of width
\(W=\max\{\log q,\Delta/16\}\) containing \(-\log v(a)\). There are at most \(2d+1\) intervals.
Groups of mass \(\tau\ge1/(100d)\) therefore retain total mass at least \(0.4\) per position.

In a retained group on \([u,u+W)\), let \(w\) be a median of \(-\log v(a)\). The halves above and
below \(w\), both including ties, have mass at least \(\tau/2\). Their first marginals have atom
and support bounds
\[
  (e^{-w},e^{u+W})\qquad\text{and}\qquad(e^{-u},e^w),
\]
respectively. In either half, with support bound \(e^\beta\), discard second coordinates of mass
greater than \(e^\beta q^{-D}e^{-\Delta/4}\). The product of the first support size
and the number of discarded coordinates is at most \(q^D e^{\Delta/4}\).
By~\eqref{eq:strip-product} we delete at most \(2e^{H+\Delta/4}\) flags. Their total
mass is at most \(2e^{-3\Delta/4}\), leaving at least \(\tau/3\) in either half.
Normalisation thus costs a factor at most \(300d\) in all atom bounds.

Subdivide each interval into pieces of length at most \(\Delta/16\), using \(B=O(H/\Delta)\) pieces
in total. For groups at \(i<j\) whose medians lie in the same piece, draw \((a_i,b_i)\) and
\((a_j,b_j)\) independently from the normalised upper half at \(i\) and lower half at \(j\),
respectively. The marginal norm bounds give
\begin{align*}
  \Prob(a_i\perp b_j)
    &=p+O\!\left(\frac d q e^{(w_j-w_i-\Delta/4)/2}\right)=p+o(1/q),\\
  \Prob(a_j\perp b_i)
    &=p+O\!\left(\frac d q e^{(W-\Delta/4)/2}\right)=o(1),
\end{align*}
since \(|w_i-w_j|\le\Delta/16\) and \(W-\Delta/4\le\log q\). By~\eqref{eq:scan-cov} the centred
product has expectation \(O(de^{-\Delta}/q)\). Expanding it bounds the probability of both
incidences by \(o(1/q)\), giving conflict probability at least \(1/(2q)\).

Write \(\tau_{ih}\) for the mass of groups at \(i\) with median in piece \(h\). Distinct pairs of
groups give disjoint events, so Cauchy--Schwarz yields
\[
  \sum_{i<j}\gamma_{ij}
  \ge\frac1{18q}\sum_h\sum_{i<j}\tau_{ih}\tau_{jh}
  \ge\frac1{36q}\left(\frac{(0.4m)^2}{B}-m\right)
  \gg\frac{m^2}{qB},
\]
where the last inequality uses \(m>qH\). This proves~\eqref{eq:scan-pairs}.

Choose \(i\) maximising \(\sum_{j\ne i}\gamma_{ij}\) and ask whether \(F_i\) is diffuse. If yes,
mark and reveal it. Either answer removes \(i\) from the round, so there are at most \(k\) such
questions.

To count marks, put \(\theta=e^{-H-\Delta}\) and use the potential
\[
 \sum_{i\ {\rm active}}\sum_f g(p_i(f)),\qquad
 g(z)=z\log(1+\theta/z),\quad g(0)=0.
\]
The function \(g\) is concave, so each position contributes at most
\(\log(1+\theta e^{H+2\Delta})=O(\Delta)\). Posterior probabilities average to their
priors, so the potential never increases in conditional expectation.

For a diffuse flag of mass \(z>0\) at \(j\ne i\), the tangent to \(g\) at \(z\)
has intercept \(z\theta/(z+\theta)\ge z/2\). Revealing a conflicting diffuse
flag at \(i\) forces the posterior mass to zero, giving a gap of at least \(z/2\)
below the tangent. Summing gives expected decrease at least \(\gamma_{ij}/2\)
at \(j\), hence \(\gg m\Delta/(qH)\) in total at a maximising step
by~\eqref{eq:scan-pairs}.

On entering \(r<m\le2r\) the potential is \(O(r\Delta)\), so there are \(O(qH)\) maximising steps
in expectation in this range. Taking \(r=2^a qH\), \(a\ge0\), gives \(O(Z)\) ranges since
\(k/(qH)\le\log q\). Including the last \(qH\) marks per round and summing over
\(O(\log(2+\Delta_0))=O(Z)\) rounds proves the bounds.

Fix all tie breaking. Each binary answer costs at most \(\log 2\) nats and each revelation at most
\(H+\Delta_0\) by the original domains. Each unmarked position costs at most \(H+2\Delta_*\) at
termination, giving~\eqref{eq:terminal} by the chain rule.
\end{proof}

Fix \(dZ^{200\,000}\le K\le H\) and put \(\epsilon=Z^{-10\,000}\).
We group positions into cells indexed by multiples \(v\) of \(K\) in \([0,H]\).
The key point is that one parameter suffices. If the first coordinates of a
diffuse flag law lie in a set of size about \(e^v\), the incidence estimate limits
how much mass can lie over a small set of second coordinates. We can therefore
use the complementary parameter \(u=D\log q-v\) throughout.

\begin{lemma}\label{lem:selection}
Let \(F\) be a random consistent sequence of at most \(k\) flags. Suppose a history
determines a set \(U\) of positions and a domain of size at most \(e^J\) for each of
them, where \(J=H+O(Z)\), and suppose
\[
 \E\big[|U|J-\Ent_h(F_U)\big]\le kK Z^{-100000}.
\]
After refining the history, all but an expected \(O(k/Z^5)\) positions of \(U\)
can be grouped into cells of at least \(Z^{100}\) positions each. At each retained
position in cell \(v\) the conditional law can be restricted to mass
\(1-O(Z^{-30000})\) and normalised to a law \(\pi\) with
\begin{equation}\label{eq:flagatoms}
 \|\pi_A\|_\infty\le e^{5K-v},\qquad
 \|\pi_B\|_\infty\le e^{5K-u},\qquad
 \|\pi\|_\infty\le e^{5K-H},
\end{equation}
where \(A,B\) denote the two marginals. Let \(T_v\) choose a uniform position in
cell \(v\) and draw a flag there from its restricted law, retaining the position.
Two independent draws from any two cells, possibly the same cell, conflict in
position order with probability at most \(\epsilon/q\), counting ties as zero.
\end{lemma}
\begin{proof}
At each position in \(U\) let \(N(a)\) count the flags over \(a\) in the original domain.
Reveal the cell
\[
 v=K\left\lfloor\frac{H-\log N(a)}K\right\rfloor .
\]
The range follows from \(1\le N(a)\le Q_d<e^H\). The fibre sizes now have upper
bound \(e^{H-v}\) and the first support has size at most \(e^{v+K+O(Z)}\), since
each of its original fibres had size greater than \(e^{H-v-K}\). Revealing all
cells costs \(O(kZ)\) nats, bringing the expected deficit to at most
\(2kK Z^{-100000}\).

\emph{Reducing dependence.}
Let \(V\) be the remaining positions, initially \(U\). While some \(E\subseteq V\)
containing at most one position per cell satisfies
\[
  \sum_{i\in V\setminus E}\MI_h(F_i;F_E)>kZ^{-60000}/q ,
\]
reveal \(F_E\) and remove \(E\), breaking ties deterministically. By the chain rule
the nonnegative quantity \(\sum_{i\in V}\Ent_h(F_i)-\Ent_h(F_V)\) decreases in
conditional expectation by the displayed sum plus
\(\sum_{i\in E}\Ent_h(F_i)-\Ent_h(F_E)\ge0\). It starts below the deficit, so the
expected number removed is \(O((H/K)qK Z^{-40000})\). The deficit itself decreases
in expectation by \(|E|J-\Ent_h(F_E)\ge0\) at each step. Thus at termination
\[
  \E\sum_{i\in V}\big(J-\Ent_h(F_i)\big)\le2kK Z^{-100000}.
\]

\emph{Bounding the atoms.}
Discard positions of individual deficit above \(K Z^{-30000}\), losing
\(O(kZ^{-70000})\) in expectation. At each remaining position delete atoms of its
conditional law \(p_i\) above \(e^{K/10-H}\). The mass lost is \(O(Z^{-30000})\),
since \(\log(p_i(F_i)e^J)\) has mean equal to the individual deficit and negative
tail bounded by \(e^{-t}\) at level \(t>0\). The first marginal is now bounded by
\(e^{K/10-v}\) by the fibre bound.

Delete second coordinates of remaining mass above \(e^{4K-u}\). There are at
most \(e^{u-4K}\) of them, so the product of their number and the first support
size is at most \(q^D e^{-3K+O(Z)}\). By~\eqref{eq:strip-product} this deletes at
most \(e^{H-3K/2+O(Z)}\) flags, of total mass \(O(e^{-K})\). Normalising
gives~\eqref{eq:flagatoms}.

\emph{Bounding conflicts.}
Let \(c_{ij}=c_{ji}\) be the conflict probability under independent restricted
draws at \(i,j\), with \(c_{ii}=0\). Before restriction the corresponding product
probability \(x\) satisfies \(x\le-\log(1-x)\le\MI_h(F_i;F_j)\) by data processing,
since the joint law assigns zero mass to conflict. Restriction costs a factor at most four.
Choose a set \(E\) of one remaining position per nonempty cell. The stopping rule gives
\[
 \sum_i\max_{j\in E}c_{ij}\le |E|+4\sum_{i\in V\setminus E}\MI_h(F_i;F_E)
 \le 2H/K+4kZ^{-60000}/q .
\]
Now choose these positions uniformly and average. The same bound holds for the sum
over \(i\) of the largest cell average of \(c_{ij}\), since the maximum of the
averages is at most the average maximum. Delete positions where this exceeds
\(\epsilon/(2q)\), then discard any cell losing over half its members. Since
\(qH/K\le kZ^{-60000}\), this costs \(O(kZ^{-50000})\) positions and at most
doubles each retained average. Dropping cells with fewer than \(Z^{100}\) positions
costs \(O((H/K)Z^{100})\) more. Averaging within each retained cell now gives
the asserted conflict bound.
\end{proof}

\Needspace{10\baselineskip}
\subsection{Covering the cells}

\begin{lemma}\label{lem:tree}
For all the cells of Lemma~\ref{lem:selection} one can describe sets of at most
\(e^{H+O(K)}\) flags per cell missing \(O(Z^{-20})\) of each \(T_v\), at total cost
\(O(qKH Z^{30})\) nats.
\end{lemma}
\begin{proof}
Put \(\zeta=Z^{-20}\), \(\delta=Z^{-30}\) and \(h_g=\lceil C q(g+K)/\zeta\rceil\)
for \(g\ge0\), with \(C\) sufficiently large. Let \(P\) be any normalised restriction
of \(T_v\) to mass at least \(\delta/100\). It satisfies~\eqref{eq:flagatoms} with
\(6K\) in place of \(5K\).

\emph{Three sampling tests.}
For \((a,b)\) drawn from \(P\) and a candidate flag \((c,y)\) put
\[
 A(y)=\Prob_P(a\perp y),\qquad B(c)=\Prob_P(c\perp b),\qquad
 J(c,y)=\Prob_P(a\perp y,\ c\perp b).
\]
Use a row of \(h\ge h_0\) independent flags from \(P\), omitting positions. Hats
denote empirical frequencies. With probability \(1-o(1)\), the tests below return sets
of at most \(e^{v+O(K)}\)
first coordinates or \(e^{H+O(K)}\) flags. We also interchange coordinates to
obtain sets of at most \(e^{u+O(K)}\) second coordinates.
\begin{enumerate}
\item To capture \(B\ge q^{-1/2}\), accept \(c\) if \(\widehat B\ge1/(2\sqrt q)\).
\item To capture \(B\le\zeta/q\), accept \(c\) if \(\widehat B\le2\zeta/q\).
Here test only a given set of size at most \(e^{v+g}\) and require \(h\ge h_g\).
\item To capture \(A,B\le q^{-1/4}\) and \(J\ge\zeta/(2q)\), accept \((c,y)\) if
\(\widehat A,\widehat B\le2q^{-1/4}\) and \(\widehat J\ge\zeta/(4q)\).
\end{enumerate}
Each candidate meeting the hypotheses is missed with probability at most \(e^{-K}\)
by Chernoff's inequality. Thus, except with probability \(o(1)\), the mass missed
among such candidates is at most \(e^{-K/2}\) simultaneously for all the
\(O(H/K)\) cell laws, by Markov's inequality.

For the first two size bounds, \eqref{eq:mix} gives at most
\(O(q^D e^{6K-u})=O(e^{v+6K})\) points with \(B\notin[1/(2q),2/q]\).
The expected numbers of other points accepted are at most
\(2q^d e^{-\Omega(h_0/\sqrt q)}\) and \(e^{v+g}e^{-\Omega(h_g/q)}\), respectively.

For test 3 a union bound excludes \(A\) or \(B\) above \(4q^{-1/4}\) with
probability \(1-o(1)\). For the rest put \(z=qJ\) and \(m=\zeta h/(4q)\).
The acceptance probability is at most \(\min\{1,(4ez/\zeta)^m\}\). Those with
\(z<q^{-1/8}\) contribute \(O(q^{2d-m/9})=o(1)\) in expectation, since \(d=o(m)\).
Otherwise \(L_P(c,y)=J-p(A+B)+p^2\ge z/(2q)\), and the acceptance probability is
at most \((4ez/\zeta)^2\). By~\eqref{eq:scan-cov} the expected contribution is
\[
 O(q^2\zeta^{-2}\|L_P\|_2^2)
 \le O(q^{2d}\zeta^{-2}\|P\|_\infty)
 \le O(q^d e^{6K}\zeta^{-2}).
\]
Markov's inequality gives all the size bounds with probability \(1-o(1)\).

If the decoder knows a supporting set of size at most \(e^{H+w}\), \(w\ge0\),
a successful row costs \(O(h(w+K))\) nats. Indeed, a uniform row on this set has
probability at least \(\tfrac12 e^{-h(w+6K)}\) of meeting the size and mass bounds,
by the atom bound on \(P\). Apply Lemma~\ref{lem:menu} to the sets returned by the
tests with the relevant target laws restricted to the hypotheses as weights.

\emph{Covering one cell.}
In products of coordinate sets keep only incident pairs. Suppose the decoder knows sets
\(U,V\) with \(|U|\le e^{v+g}\), \(|V|\le e^{u+g}\), and a set \(F\) of at most
\(e^{H+O(K)}\) flags. Since \(v+u=D\log q\), \eqref{eq:strip-product} bounds the
number of flags in \(U\times V\) by \(2e^{H+2g}\). We describe a set \(F'\) of
at most \(e^{H+O(K)}\) flags covering \(T_v\) on \(F\cup(U\times V)\) up to mass \(2\delta\), at cost
\(O(qK(g+K)Z^{25})\). Keep \(F\) and work on \((U\times V)\setminus F\).

We first seek sets of flags and second coordinates. While the remaining mass
\(w\) is at least \(\delta\), cut it in position order into earlier and later
parts of mass at least \(w/3\) each, possible since each position has mass at most
\(Z^{-100}\). Normalise to laws \(P,Q\) on \((a,b),(c,y)\), respectively. Use rows
of length \(h_0\) from \(U\times V\), interchanging coordinates in test 1.

If \(\Prob_Q(c\perp b)\ge q^{-1/2}\) on at least \(0.1\) of \(P\), test 1 from
\(Q\) gives a set of second coordinates. Otherwise restrict \(P\) to the
complement and renormalise. Then \(\E_Q B\le q^{-1/2}\), so \(B\le q^{-1/4}\)
except on \(Q\)-mass at most \(q^{-1/4}\). The order and the conflict bound for
two draws from \(T_v\) give \(\E_Q(A-J)\le 20\epsilon/(qw^2)\).
\begin{itemize}
\item If \(A\ge q^{-1/4}\) on at least \(0.1\) of \(Q\), test 1 from \(P\) gives
second coordinates.
\item If \(A\le\zeta/q\) on at least \(0.1\) of \(Q\), apply
Proposition~\ref{prop:learn} to the first marginal of \(P\) and the second
marginal of \(Q\) conditioned on this event. Their incidence probability is at
most \(\zeta/q\). With \(m=\max\{1,e^{v-6K}\}\), \(n=\max\{1,e^{u-6K}\}\) we have
\(mn\ge q^D e^{-12K}\) and gaps \(O(g+K)\). Thus at most
\(O(q^D/m)\le e^{u+O(K)}\) second coordinates cover at least \(0.9\) of the
conditioned marginal.
\item Otherwise at least \(0.7\) of \(Q\) satisfies the hypotheses of test 3,
since \(\Prob_Q(A-J>\zeta/(2q))=o(1)\). This gives a set of flags.
\end{itemize}
Delete all flags covered by the resulting set. Each step removes at least
\(0.01w\) in mass, so \(O(\log Z)\) steps suffice. Repeat from the original
restriction with order reversed and coordinates interchanged. This uses only the atom bounds and
\(u+v=D\log q\), so \(u\) need not be a grid point. Take the product
of the two unions of coordinate sets and add all the flag sets and \(F\).
By~\eqref{eq:strip-product} this yields the required \(F'\). Each row costs
\(O(h_0(g+K))\) and the proposition costs \(O(qK(g+K)Z^{20})\) per use, giving
the stated cost.

\emph{Sharing the cost.}
Group the cells by the residue of \(v/K\) modulo \(40\), and recursively split
each class at its median \(v\). At a node with ancestor bounds
\(\lambda\le v\le\rho\) (initially \(0,H\)), maintain sets
\[
 |F|\le e^{H+O(K)},\qquad
 |U|\le e^{\rho+O(K)},\qquad |V|\le e^{D\log q-\lambda+O(K)} .
\]
At depth \(\ell\) each cell in the subtree must have mass at most \(\ell\delta\)
outside \(F\cup(U\times V)\). Start with \(F\) empty and both coordinate sets full.

Take \(g=\rho-\lambda+C_1K\) for a sufficiently large absolute \(C_1\). The
one-cell argument gives \(F'\) missing at most \((\ell+2)\delta\) of the median
cell. Split its law on \(F'\) in position order into parts of original mass at
least \(0.3\) each. From each normalised part send a row of length \(h_g\) at
cost \(O(h_g K)\) since \(F'\) is known.

On the left, replace \(U\) by the points of \(U\) passing test 1 or 2 from either
row, and add to \(F\) all flags passing test 3 from either row. On the right do
the same with \(V\) and interchanged coordinates. The new sizes are at most
\(e^{v+O(K)}\) and \(e^{u+O(K)}\), respectively, with absolute constants independent
of \(C_1\). Taking unions in \(F\) over \(O(Z)\) levels preserves its size bound.

For a left descendant \(v'\le v-40K\), put \(u'=D\log q-v'\). Then
\(v+u'\ge D\log q+40K\). Thus for either row law, \eqref{eq:mix} gives
\[
 \Prob_{T_{v'}}\{A\notin[1/(2q),2/q]\}
 \le O(q^D e^{6K-v}e^{5K-u'})=O(e^{-29K}).
\]
Except on a further \(O(\epsilon/\zeta)\), the conditional conflict probability
with either row law is at most \(\zeta/(2q)\) by Markov's inequality. For such a
target in \(U\times V\), choose a row whose positions are entirely before or
entirely after the target. If \(B\ge q^{-1/4}\) or \(B\le\zeta/q\), a coordinate
test applies. Otherwise either \(A-J\) or \(B-J\) is the conflict probability
according to the order, so \(J\ge\zeta/(2q)\) and test 3 applies. Including the
missed masses, the extra loss is at most \(\delta\). The right subtree follows by
symmetry using \(v'+u\ge D\log q+40K\).

At each depth within a class the intervals have disjoint interiors. There are
\(O(H/K)\) nodes and \(O(Z)\) depths, so \(\sum(g+K)=O(HZ)\). Summing
\(O(qK(g+K)Z^{25})\) per node gives the total cost, with loss \(O(Z\delta)\)
per cell. All cell indices, lengths and tree shapes cost only polynomially many
further nats in \(\log q\).
\end{proof}

\begin{proof}[Proof of Proposition~\ref{th:main}]
Suppose that every list of \(N\) flags has a consistent subsequence of length \(k\), and select one
by a fixed rule. We will successively take subsequences of deterministic lengths \(\ell\in[k/2,k]\)
and condition at most \(O(Z)\) times on events of conditional probability at least \(1/2\). At
every stage the current sequence \(F\) is consistent. Lemma~\ref{lem:subseq} with
\(M=Q_D Q_d\ge q^{2d-1}\) gives
\begin{equation}\label{eq:mainent}
  \Ent(F)\ge \ell\big(H+A_0(d+\log Z)\big)-O(k),
\end{equation}
since \(N\le q^d H e^{-A_0d}\) and \(\ell\ge qH Z^{A_0}/2\).

Take successive scales \(K_0=H\), \(K_i=\max\{dZ^{200\,000},K_{i-1}/2\}\) until the minimum scale
is reached, after \(O(Z)\) steps. Before step \(i\), suppose a message of entropy
\(\Lambda\le qHK_{i-1}Z^{40}\) gives a common domain of size at most \(e^{H+C_0K_{i-1}}\) for all
positions, with \(C_0\ge1\) a sufficiently large absolute constant. Initially the empty message and
all flags suffice.

Apply Lemma~\ref{lem:scan} with this history and \(\Delta_0=\min\{H,C_0K_{i-1}\}\). Write \(h\) for
the resulting history, \(U\) for the unmarked positions and \(J=H+2\Delta_*=H+O(Z)\). Keeping the
entropy deficit in the chain rule gives
\begin{equation}\label{eq:mainentropy}
 \Ent(F)+\E\big[|U|J-\Ent_h(F_U)\big]
 \le\ell H+\Lambda+O(kZ+qHZ^2\Delta_0).
\end{equation}
Indeed the questions cost \(O(kZ)\), and each mark costs at most \(H+\Delta_0\). Comparing
with~\eqref{eq:mainent}, the expected deficit is at most \(kK_i Z^{-100000}\), since
\(K_{i-1}\le2K_i\), \(K_i\ge dZ^{200\,000}\) and \(k\ge qHZ^{10^6}\).

Apply Lemma~\ref{lem:selection} with \(K=K_i\), then take the union of the sets from
Lemma~\ref{lem:tree}. There are \(O(H/K)\) cells, so the union has size at most
\(e^{H+C_0K}\) for \(C_0\) large enough. Its description alone, padded to fixed length, costs
\[
 O(qKH Z^{30})\le qHK Z^{40}
\]
nats. All choices can be made from the refined history and its conditional laws. Thus the expected
number lost by keeping only grouped positions whose flags belong to the union is \(O(k/Z^5)\),
including the marks and the losses from restriction. With probability at least \(1/2\), at least
\(\ell-\lceil k/Z^3\rceil\) survive. Condition on this event and keep precisely that many survivors
in order. The message length bound survives conditioning, and the total length loss is \(o(k)\).

At the final scale the message has entropy \(O(qHdZ^{200\,040})=o(kd)\), and
\(qHZ^2\Delta_0=o(kd)\) for \(\Delta_0=C_0dZ^{200\,000}\). By~\eqref{eq:terminal},
\[
 \Ent(F)\le\ell H+C_1k\big(\log(d+1)+\log Z\big)+o(kd)
\]
for an absolute \(C_1\) independent of \(A_0\), as only \(qHZ^{10^6}\le k\le qH\log q\) was used.
Taking \(A_0>\max\{10^6,4C_1+100\}\) contradicts~\eqref{eq:mainent} since \(\ell\ge k/2\). Thus
some list has no consistent subsequence of length \(k\), proving the proposition after enlarging
\(B\) to absorb rounding.
\end{proof}

\section{The upper bound}\label{sec:upper}

We work with a red-blue colouring of the edges of \(K_n\). Write \(J\) for the adjacency matrix of
the red graph with ones on the diagonal, and \(J_v\) for its row at \(v\). Thus \(1-J_v\) is the
indicator of the set of blue neighbours of \(v\). For a measure \(\nu\) on the vertex set we write
\((J\nu)(v)=\int J_v\,d\nu\).

For a probability measure \(\mu\) on the vertex set, we regard a matrix \(A\) as the kernel of the
operator
\[
 (Ax)(a)=\int A(a,b)x(b)\,d\mu(b)
\]
on \(L^2(\mu)\). All operators on this space are restricted to the support of \(\mu\). We use
\(\|\cdot\|_{\op}\) and \(\|\cdot\|_{\HS}\) for the operator and Hilbert--Schmidt norms,
respectively. In particular, \(\|A\|_{\HS}^2=\iint |A(a,b)|^2\,d\mu(a)d\mu(b)\). For self-adjoint
operators we write \(A\succeq B\) if \(A-B\) is positive semidefinite. We write \(B_+\) for the
positive part of a self-adjoint operator \(B\), and \(\ind\) for the constant function one.

We build a blue clique one vertex at a time, keeping a probability measure on the common blue
neighbourhood of the vertices chosen so far. The following lemma reduces Theorem~\ref{th:upper} to
finding a vertex and a change of measure violating~\eqref{stall}. We do this in
Section~\ref{sec:third} by correcting the measure in the directions of the largest eigenvalues
of a regularised red kernel. For the remaining directions we need a third moment bound.
Section~\ref{sec:sdpi-restriction} reduces the required fourth moment estimates to estimating
quadratic functions from noisy data. Sections~\ref{sec:psd-restriction} and~\ref{sec:hybrid}
supply the estimates specific to red neighbourhoods.

\Needspace{13\baselineskip}
\begin{lemma}\label{reduction}
If Theorem~\ref{th:upper} fails, there is a sequence of red-blue colourings of \(K_n\) and
probability measures \(\mu\) on their vertex sets, with \(t\to\infty\) and
\[
 t^{1/3}\le H=\log n\le t,\quad D=10^{-14}H,\quad k=10^{-17}H,\quad
 q=p^{0.9999},\quad t^{-1}\le p,\quad pt=o(H),
\]
such that \(p(\log t)^A\to0\) for every fixed \(A>0\). We have
\begin{align}
 \|\mu\|_\infty&\le e^{4k}/n,\qquad J\ind\le4p
               \quad\text{on }\supp\mu,\label{deg}\\
 \mu\{x:(J\nu)(x)>q\}&\le e^{-10D}
       \quad\text{for every probability measure \(\nu\) with }
        \|\nu\|_\infty\le n^{-1/2}.\label{drc}
\end{align}
For mean-zero functions \(z\) we have \(\langle z,Jz\rangle\ge -(5p/k)\|z\|_2^2\). For every
\(v\in\supp\mu\) and every probability measure \((1+\Delta)\mu\) supported on \(\{J_v=0\}\),
\begin{equation}\label{stall}
 \frac{k}{p}\langle\Delta,J\Delta\rangle+5\|\Delta\|_2^2>\frac{k}{2t}.
\end{equation}
\end{lemma}
\begin{proof}
Failure gives counterexamples with \(A=C\to\infty\) and \(t\to\infty\), since increasing \(A\)
covers any finite set of exceptions. Put \(a=s-2\), \(n_i=r(i+2,t)-1\) and choose \(j\) attaining
\[
 b=\max_{1\le i\le a}\frac{i\log(t/i)}{t}(n_i/t)^{1/i}.
\]
Taking \(i=a\) gives \(b\to\infty\) since \(a\ge s/2\) and \(n_a\ge r(s,t)/2\). The fixed-\(i\)
bound of Ajtai, Koml\'os and Szemer\'edi~\cite{AKS} forces \(j\to\infty\). Write \(\ell=\log(t/j)\)
and put
\[
 n=n_j,\qquad p=\frac{4e j\ell}{bt}.
\]
The binomial bound \(n\le(e(t+j)/(j+1))^{j+1}\) gives \(b\le10\ell\). Thus
\[
 H=\log n=\log t+j\log(bt/(j\ell))\sim j\ell,\qquad
 \log(1/p)\sim\ell,
\]
as \(\log t=\ell+\log j=o(j\ell)\). In particular \(pt=o(H)\), \(p\ge t^{-1}\), and
\(p(\log t)^B\to0\) for every fixed \(B\) since \(j\le s\le t/(\log t)^C\). Also \(H\le t\)
eventually. Take \(D,k,q\) as in the statement.

Choose a colouring on \(n\) vertices with no red \(K_{j+2}\) and no blue \(K_t\). For
\(1\le i\le r=\lfloor j/10^7\rfloor\), maximality of \(b\) gives
\[
 \frac{n_{j-i}}{n}\le
 \left(\frac{j\ell}{bt}\right)^i
 \left(\frac{j}{j-i}\right)^{j-i}\le (p/4)^i.
\]
Every red \(i\)-clique has at most \(n_{j-i}+i\le np^i\) common closed red neighbours, since
\(np^i\ge e^{0.99H}\).

\smallskip
\noindent\emph{Sparse neighbourhoods.}
For \(\nu\) as in~\eqref{drc}, let \(B=\{J\nu>q\}\) and \(\beta=|B|/n\). Suppose
\(\beta\ge e^{-50D}\). Intersect the closed red neighbourhoods of \(u=\lfloor j/10\rfloor\)
independent uniform vertices of \(B\) to obtain \(Y\). Writing \(d_B(x)\) for the fraction of \(B\)
in the closed red neighbourhood of \(x\), Jensen gives
\(\E\nu(Y)=\int d_B^u\,d\nu\ge(\int d_B\,d\nu)^u\ge q^u\). On the other hand each fixed red
\(r\)-clique lies in \(Y\) with probability at most \((p^r/\beta)^u\).

Let \(M=\lceil(2et/r)^r\rceil\), so every \(M\) distinct vertices contain a red \(r\)-clique by the
binomial bound. If \(\nu(Y)\ge 2M^2 n^{-1/2}\), then \(M\) independent draws from \(\nu\)
conditioned on \(Y\) are distinct with probability at least \(1/2\) by the atom bound. A union
bound over the \(r\) positions of a clique shows that \(r\) draws from the original \(\nu\) form a
red clique in \(Y\) with probability at least \(\nu(Y)^r/(2M^r)\) for this fixed \(Y\). Averaging,
\[
 q^{ru}\le\E\nu(Y)^r
 \le 2M^r(p^r/\beta)^u+(2M^2 n^{-1/2})^r.
\]
This is impossible. Indeed \(\log M\sim H/10^7\), so the \((ru)\)-th roots of the two terms are at
most \(p^{0.99999}\) and \(p^4\), respectively, whereas \(q=p^{0.9999}\). Thus \(\beta<e^{-50D}\),
proving~\eqref{drc} for every \(\mu\) satisfying the atom bound in~\eqref{deg}.

\smallskip
\noindent\emph{Choosing the measure.}
On each nonempty available set minimise, over probabilities supported there,
\[
 \Psi(\xi)=k\left(p^{-1}\sum_{x,y}J(x,y)\xi_x\xi_y+
                    \sum_x \xi_x(n\xi_x)^{1/k}-1\right).
\]
For a minimiser \(\mu\) with \(\Psi(\mu)\le2k\), put \(d_x=(J\ind)(x)/p\) and
\(w_x=(n\mu_x)^{1/k}\). Write bars for \(\mu\)-averages. Jensen gives \(\bar w\ge1\), while
\(\bar d+\bar w\le3\). The first derivatives agree on the support. Averaging them gives
\[
 2kd_x+(k+1)w_x=2k\bar d+(k+1)\bar w .
\]
Thus \(d_x\le3\) and \(w_x\le5\) for \(k\ge1\), proving~\eqref{deg} since \(n\mu_x=w_x^k\). For any
probability \((1+\Delta)\mu\), concavity gives
\(z^{1+1/k}\le z(1+(z-1)/k)\) for \(z=1+\Delta_x\ge0\). The linear terms cancel, leaving
\begin{equation}\label{score}
 \Psi((1+\Delta)\mu)-\Psi(\mu)
 \le(k/p)\langle\Delta,J\Delta\rangle+5\|\Delta\|_2^2.
\end{equation}
Taking small multiples of any mean-zero function proves the lower bound on the quadratic form by
minimality.

Initially the uniform law has potential at most \(k\) by the degree bound for \(i=1\).
Whenever~\eqref{stall} fails, add the witnessing vertex to the blue clique and restrict the
available set to its blue neighbours. By~\eqref{score} the minimum increases by at most \(k/(2t)\),
so it stays below \(2k\) for \(t\) steps. Since there is no blue \(K_t\), at some
stage~\eqref{stall} holds for every choice.

Finally, fix \(v\in\supp\mu\), put \(d=\int J_v\,d\mu\le4p\) and take
\[
 \Delta=\frac{d-J_v}{1-d},\qquad
 \nu=\frac{J_v+4p}{d+4p}\,\mu .
\]
Then \((1+\Delta)\mu\) is supported on the blue neighbours, \(\|\Delta\|_2^2=d/(1-d)\le8p\) and
\(|\Delta|\mu\le 16p\nu\). Since \(\nu\le p^{-1}\mu\) and \(\log t=o(H)\), its atoms are at most
\(n^{-1/2}\). Thus~\eqref{drc} gives
\[
 \langle\Delta,J\Delta\rangle\le (16p)^2\int J\nu\,d\nu
 \le (16p)^2(q+p^{-1}e^{-10D})=O(p^2q).
\]
If \(H<t^{1/3}\), then \(p=o(H/t)\) implies \(kq=o(1)\), making the left side of~\eqref{stall}
\(O(p)=o(k/t)\), a contradiction.
\end{proof}

Henceforth \(t^{1/3}\le H\le t\), \(D\asymp H\), \(p\ge t^{-1}\) and \(q=p^{0.9999}\).
The notation \(\lesssim_{\log}\) allows a factor \(C(\log t)^C\), absorbed by any fixed
power of \(1/p\) since
\begin{equation}\label{eq:absorb}
 p^\alpha(\log t)^B=o(1)\qquad(\alpha,B>0\text{ fixed}).
\end{equation}
For a kernel \(0\le J(v,x)\le1\) with marginal laws \(\pi,\mu\) on finite sets, the
sparsity condition we need is
\begin{equation}\label{eq:sparsity}
 \begin{aligned}
 \pi\{v:\textstyle\int J(v,x)\,d\nu(x)>q\}&\le e^{-D}
        &&(\nu\le e^D\mu),\\
 \mu\{x:\textstyle\int J(v,x)\,d\nu'(v)>q\}&\le e^{-D}
        &&(\nu'\le e^D\pi).
 \end{aligned}
\end{equation}
Here \(\nu,\nu'\) range over probability measures. Replacing either or both marginal laws by
probabilities of relative density at most \(e^{D/2}\) preserves~\eqref{eq:sparsity} with \(D/2\).
For the law of Lemma~\ref{reduction},~\eqref{eq:sparsity} holds with \(\pi=\mu\) by symmetry and
\eqref{drc}, since \(e^D\|\mu\|_\infty\le n^{-1/2}\).

\section{Gaussian observations and bilinear forms}\label{sec:sdpi-restriction}

We condition each input on a label so that a noisy observation explains at most a quarter
of the variance of any function. We then show that estimating quadratic functions from
the observation controls mixed fourth moments of bilinear forms.

Throughout this section the inputs are finite, \(t\) is sufficiently large,
\(m=2\lceil100\log t\rceil+1\), and \(C\) is a variable absolute constant. Write
\(D(\alpha\Vert\beta)=\int\log(d\alpha/d\beta)\,d\alpha\) for relative entropy and
\(\|B\|_{[p]}=(\E\|B\|_{\op}^p)^{1/p}\) for the \(L^p\) norm of a random matrix's operator norm.

\begin{lemma}\label{lem:sdpi-local}
Let \(a\) have law \(\pi\), and let the conditional densities \(K_a\) of an observation \(W\) be
positive with \(D(K_a\Vert K_b)\le2S\) for all \(a,b\), where \(S>0\). This includes
\(W=\sqrt S\,u_a+G\) for \(\|u_a\|\le1\) and an independent standard Gaussian vector \(G\). There
is a finite label \(L\), conditionally independent of \(W\) given \(a\), such that each law
\(\pi_l\) of \(a\) given \(L=l\) satisfies
\[
 e^{-8S}\pi\le\pi_l\le e^{8S}\pi.
\]
Under each such law, every centred real function \(f\) of \(a\) satisfies
\begin{equation}\label{eq:sdpi-mc}
 \E|\E[f(a)\mid W]|^2\le\tfrac14\E f(a)^2.
\end{equation}
The same inequality holds on independent products, with both inputs and both observations used
together.
\end{lemma}
\begin{proof}
Write \(K\nu=\sum_a\nu(a)K_a\). Among finite mixtures \(\pi=\sum_l p_l\pi_l\) maximise
\(\sum_l p_l\Phi(\pi_l)\), where
\[
 \Phi(\nu)=D(K\nu\Vert K\pi)-\tfrac14D(\nu\Vert\pi).
\]
A maximum exists since \(K\nu/K\pi\) is uniformly bounded on the simplex over \(\supp\pi\), so
\(\Phi\) is continuous and its graph has compact convex hull. Sample \(L\) given \(a\) with
\(\Prob(L=l,a=b)=p_l\pi_l(b)\), retaining the channel \(K_a\) at every label.

Every active \(\pi_l\) has full support there. Transferring joint mass at a missing coordinate from
a label containing it would have infinite positive derivative in the discrete term and finite
derivatives in the output terms, since
\(\int K_a\log(K\nu/K\pi)=D(K_a\Vert K\pi)-D(K_a\Vert K\nu)\) and both divergences are in
\([0,2S]\) by convexity. At an interior optimum the derivative with respect to \(p_l\pi_l(a)\) is
independent of \(l\), giving
\[
 \tfrac14\log\frac{\pi_l(a)}{\pi(a)}=c_a-D(K_a\Vert K\pi_l).
\]
Comparing labels and averaging gives the pointwise bounds.

Splitting \(\pi_l\) equally into \((1\pm\eta f)\pi_l\) cannot improve the objective. Since the
output densities become \((1\pm\eta\E[f\mid W])K\pi_l\), the second derivative at zero
gives~\eqref{eq:sdpi-mc}. On products, decompose each \(L^2\) space into constants and centred
functions. Conditional expectation is a tensor product and has norm at most \(1/2\) on each
nonconstant component, whose images are mutually orthogonal.
\end{proof}

\begin{lemma}\label{lem:sdpi-mat}
Under a conditional law from Lemma~\ref{lem:sdpi-local}, let \(B(a)\) be a real matrix with at
most \(2t^{25}\) rows and columns and let \(\widehat B(W)\) be any estimator of it.
For every odd \(m\ge 2\lceil100\log t\rceil+1\) for which the moments exist,
\begin{equation}\label{eq:sdpi-mat}
 \|B-\E B\|_{[2m]}\le C m\|\widehat B-B\|_{[2m]}.
\end{equation}
\end{lemma}
\begin{proof}
Pass to self-adjoint dilations, which preserve operator norms. Write \(D=B-B'\) and
\(\widehat D=\widehat B-\widehat B'\) using independent copies. Put
\(N_p(A)=(\E\operatorname{tr}|A|^p)^{1/p}\), \(x=N_{2m}(D)\) and \(y=N_{2m}(\widehat D-D)\). As
\(D^m\) is centred by oddness, the product form of~\eqref{eq:sdpi-mc} applied entrywise and
optimality of conditional expectation give
\[
 \tfrac{\sqrt3}{2}x^m\le N_2(\widehat D^m-D^m)\le(x+y)^m-x^m.
\]
The upper bound follows by expanding \(\widehat D=D+(\widehat D-D)\) and applying Schatten and
scalar H\"older to each word. Thus \(x\le Cmy\) since \((1+\sqrt3/2)^{1/m}-1\ge c/m\). Jensen
bounds the left side of~\eqref{eq:sdpi-mat} by \(x\), while \(y\) is at most
\(2(4t^{25})^{1/(2m)}\) times the estimation error in that inequality.
\end{proof}

\subsection{Quadratic estimates}

For a four-tensor \(F\) write \(F[x,y]_{ij}=\sum_{k,l}F_{ijkl}x_k y_l\). Let \(a(F)\) be
the largest operator norm of the four matrix flattenings separating the output indices,
namely \(1|234\), \(2|134\), \(13|24\) and \(14|23\). All index sizes are at most \(2t^{25}\).
Here \(\|\cdot\|_{\HS}\) denotes the Euclidean norm of the entries.

For independent standard Gaussian vectors \(G,G'\) and integers \(h\ge m\),
\begin{equation}\label{eq:sdpi-chaos}
 \|F[G,G']\|_{[2h]}\le C h\,a(F).
\end{equation}
Indeed, a Gaussian series \(\sum_i g_i B_i\) of polynomial dimensions has \([2h]\) norm at
most \(C\sqrt h\) times the larger operator norm of the horizontal and vertical concatenations
of the \(B_i\). With \(D_i\) the self-adjoint dilations and \(Z=\sum_i g_iD_i\), integration
by parts gives
\[
 \E\operatorname{tr}Z^{2h}
 =\sum_i\sum_{j=0}^{2h-2}\E\operatorname{tr}(D_i Z^j D_i Z^{2h-2-j})
 \le (2h-1)\left\|\sum_iD_i^2\right\|_{\op}\E\operatorname{tr}Z^{2h-2}.
\]
Diagonalise \(Z\) and apply weighted AM--GM for the inequality, then iterate.
Applying the series estimate twice, first conditioning on \(G'\), gives precisely the four
flattenings in~\eqref{eq:sdpi-chaos}.

Fix a conditional law from Lemma~\ref{lem:sdpi-local} for the Gaussian observation and put
\(X=u_a-\E u_a\). Then
\begin{equation}\label{eq:sdpi-quadratic}
 \|\E XX^{\mathsf T}\|_{\op}\le 1/(3S),\qquad
 \|F[X,X]-\E F[X,X]\|_{[2m]}\le C m^3 a(F)/S .
\end{equation}
Indeed, in a unit direction of variance \(v>0\) the squared correlation with the corresponding
observation is \(Sv/(1+Sv)\le1/4\) by~\eqref{eq:sdpi-mc}. For a linear matrix map \(A\),
using \(A(X+G/\sqrt S)\) as estimator in~\eqref{eq:sdpi-mat} gives
\(\|A(X)\|_{[2m]}\le Cm\|A(G)\|_{[2m]}/\sqrt S\).

To estimate \(F[X,X]\), add and subtract fresh standard Gaussian noise from the centred
observation and rescale. This produces \(X+\sqrt{2/S}\,G_1\) and \(X+\sqrt{2/S}\,G_2\)
with independent standard noises. Use them in the two slots of \(F\). The linear bound
at fixed \(G_2\) controls \(\|F[X,G_2]\|_{[2m]}\) by \(Cm\|F[G_1,G_2]\|_{[2m]}/\sqrt S\),
and similarly in the other slot. Now~\eqref{eq:sdpi-chaos} bounds the estimation error by
\(Cm^2a(F)/S\), proving~\eqref{eq:sdpi-quadratic} by Lemma~\ref{lem:sdpi-mat}. Independent
randomisation is allowed by conditioning on the added noise.

\begin{lemma}\label{lem:sdpi-four}
Suppose \(X\in\mathbb R^d\) is centred with \(\|X\|\le2t^2\), \(d\le t^{25}\), and put
\(M=\E XX^{\mathsf T}\), \(a=\|M\|_{\op}\). Assume
\begin{equation}\label{eq:quadratic-bound}
 a\le B,\qquad \|F[X,X]-\E F[X,X]\|_{[2m]}\le B\,a(F)
\end{equation}
for all four-tensors of side length \(d\). If \(a\ge t^{-400}\), the fourth cumulant
\[
 T_{ijkl}=\E X_iX_jX_kX_l-M_{ij}M_{kl}-M_{ik}M_{jl}-M_{il}M_{jk}
\]
satisfies
\begin{equation}\label{eq:sdpi-four}
 \|T\|_{\HS}\le Cm B a\sqrt d .
\end{equation}
\end{lemma}
\begin{proof}
For a test \(F\) supported on a rank \(r\) orthogonal projection \(P\) in its first index, we have
\begin{equation}\label{eq:sdpi-dual}
 |\langle T,F\rangle|\le C B a\sqrt{rd}\,a(F).
\end{equation}
The first two terms pair to \(\E (PX)^{\mathsf T}(F[X,X]-\E F[X,X])X\). Apply
H\"older and~\eqref{eq:quadratic-bound}, using
\[
 \big\|\|PX\|\big\|_{L^{4m/(2m-1)}}\le
 (2t^2)^{1/(2m)}(ra)^{1/2-1/(4m)}\le C\sqrt{ra}
\]
for \(r>0\), and likewise with \(P=I\). Each crossed term is bounded by
\(a(F)\|PM\|_{\HS}\|M\|_{\HS}\le a(F)a^2\sqrt{rd}\) in the corresponding flattening.
By symmetry we may choose any two output indices.

Assume \(\tau=\|T\|_{\HS}>0\). Diagonalise the Gram matrix of the rows of \(T\) in the
split \(1|234\), the same matrix for every single index. Group its eigenvalues into
\([0,\tau^2/d]\) and \((2^{j-1},2^j]\tau^2/d\) for \(j\ge1\).
Partition the entries of \(T\) by the largest band among their four indices and the first
index attaining it. Each of the \(O(m)\) pieces \(U\) is a product of four orthogonal
projections applied to \(T\). If the largest band ends at \(s^2\), all four single-index
flattenings of \(U\) have norm at most \(s\), and the distinguished index has rank
\(r\le2\tau^2/s^2\) since the Gram matrix has trace \(\tau^2\).

To use~\eqref{eq:sdpi-dual}, we also need control of the two-against-two splits. For each
such split retain the singular terms of \(U\) above \(s\), calling their sum \(E\). For
example, in \(12|34\) write
\[
 E_{ijkl}=\sum_{\alpha}\sigma_\alpha(A_\alpha)_{ij}(B_\alpha)_{kl},
 \qquad \sigma_\alpha>s ,
\]
with both families orthonormal in Frobenius norm. All single-index norms of \(E\) remain
at most \(s\), since truncation is an orthogonal projection on the opposite pair. Thus
\(\sum_\alpha\sigma_\alpha^2 A_\alpha A_\alpha^{\mathsf T}\preceq s^2 I\), and similarly
for either matrix and its transpose. In the split \(13|24\), multiplication of a block
row by a block column gives
\[
 \left\|\sum_\alpha\sigma_\alpha A_\alpha\otimes B_\alpha\right\|_{\op}
 \le\left\|\sum_\alpha\sigma_\alpha^2 A_\alpha A_\alpha^{\mathsf T}\right\|_{\op}^{1/2}
    \left\|\sum_\alpha B_\alpha^{\mathsf T}B_\alpha\right\|_{\op}^{1/2}\le s .
\]
Transposing \(B_\alpha\) handles \(14|23\). Hence we may test each \(E\) using the
distinguished index and its partner in its own split. The remainder \(U-\sum E\) has
every flattening norm at most \(4s\), by subtracting the singular terms for that split
first. All these tests retain the original support projections. Consequently
\[
 \|U\|_{\HS}^2=\langle T,U\rangle\le C B a\sqrt{rd}\,s\le C B a\sqrt d\,\tau .
\]
Summing over the orthogonal pieces proves the result.
\end{proof}

\subsection{Mixed fourth moments}\label{sec:sdpi-orders}

\begin{lemma}\label{lem:mixed}
Let \(u=u(v),z=z(x)\in\mathbb R^r\), \(r\le t^{25}\), be independent vectors of norm at
most \(t^2\), and suppose their centred versions both satisfy~\eqref{eq:quadratic-bound}
with the same \(B\). Put \(g=\langle u,z\rangle\) and \(s=\|g\|_2\). There is a decomposition
\(g=g_1+g_2\) with
\begin{equation}\label{eq:mixed-four}
 \|g_1\|_{L_x^2 L_v^4}+\|g_2\|_{L_v^2 L_x^4}
 \le C m^2\big(s+\sqrt{Bs}\big)+t^{-75}.
\end{equation}
\end{lemma}
\begin{proof}
Writing \(u=\bar u+X\), \(z=\bar z+Y\) as means plus fluctuations splits \(g\) into four
orthogonal terms. Those involving a mean have mixed norm at most \(s\) when the inner
variable is one on which they are constant.

For the centred product take spectral projections \(P_a\) of \(M_X=\E XX^{\mathsf T}\)
on dyadic bands \((a/2,a]\). Within each \(P_a\) take spectral projections \(Q_{ab}\) of
the compression \(P_a M_Y P_a\) on \((b/2,b]\), where \(M_Y=\E YY^{\mathsf T}\).
Keep upper endpoints at least \(t^{-360}\) in both steps. The omitted projections have
total contribution of squared \(L^2\) norm \(O(r t^4 t^{-360})\), by bounding the discarded
variance of \(X\) in the first step and of \(Y\) in the second. As this error is bounded
pointwise by \(4t^4\), its \(L^4\) norm is at most \(t^{-75}\).

For each nonzero \(Q_{ab}\) of rank \(d=d_{ab}\), write \(X',Y'\) for the projections
onto its range. Their covariances are between \(aI/2,aI\) and \(bI/2,bI\) respectively, and
\[
 \sum_{a,b} dab\le2\sum_a a\,\operatorname{tr}(P_a M_Y)
 \le4\operatorname{tr}(M_X M_Y)\le4s^2 .
\]
Both vectors inherit~\eqref{eq:quadratic-bound} by extending tests by zero. First suppose
\(a\ge b\). With \(T_X,T_Y\) their fourth cumulants, we have
\begin{align*}
 \E_{Y'}\big(\E_{X'}|\langle X',Y'\rangle|^4\big)^{1/2}
 &\le \sqrt3\,a\E\|Y'\|^2+
      \sqrt{\|T_X\|_{\HS}\big(\|T_Y\|_{\HS}+3db^2\big)}\\
 &\le Cm\big(dab+B\sqrt{dab}\big).
\end{align*}
Indeed, expand the fourth moment in \(X'\) and use Jensen on the absolute cumulant term.
For its sign \(\epsilon=\epsilon(Y')\), Cauchy--Schwarz gives
\[
 \E|\langle T_X,(Y')^{\otimes4}\rangle|
 \le \|T_X\|_{\HS}\|\E[\epsilon\,(Y')^{\otimes4}]\|_{\HS}
 \le \|T_X\|_{\HS}\|\E (Y')^{\otimes4}\|_{\HS}.
\]
The last inequality follows on squaring, since the inner product of two fourth tensor
powers is nonnegative. The three covariance products for \(Y'\) each have Frobenius norm
at most \(db^2\). The second line now follows from Lemma~\ref{lem:sdpi-four} and
\(d^{3/2}ab^2\le(dab)^{3/2}\). If \(a<b\), interchange the ends.

Place this term in \(g_1\) if \(a\ge b\), and in \(g_2\) otherwise. With \(w=\sqrt{dab}\),
its mixed norm is at most \(C\sqrt m(w+\sqrt{Bw})\). There are \(O(m^2)\) terms and
\(\sum w^2\le4s^2\), so H\"older gives \(\sum w=O(ms)\) and
\(\sum\sqrt w=O(m^{3/2}\sqrt s)\). Adding the error to \(g_1\) proves~\eqref{eq:mixed-four}.
\end{proof}

\section{A restriction estimate for positive semidefinite matrices}\label{sec:psd-restriction}

We record a matrix estimate for use here and in Section~\ref{sec:hybrid}. Let \(Y_i\)
be adapted self-adjoint matrices of polynomial dimension with \(\|Y_i\|_{\op}\le L\) and
\(\E_{i-1}Y_i^2\preceq vI\), writing \(\E_{i-1}\) for expectation given the past. Then
\begin{equation}\label{eq:matrix-avg}
 \left\|\sum_{i=1}^n(Y_i-\E_{i-1}Y_i)\right\|_{[j]}
 \le C(\sqrt{jnv}+jL)\qquad(j\ge \log t).
\end{equation}
Indeed \(e^x\le1+x+x^2\) on \([-1,1]\) gives
\(\E_{i-1}\exp(\theta(Y_i-\E_{i-1}Y_i))\preceq e^{\theta^2v}I\) for \(|\theta|\le1/(2L)\).
By Golden--Thompson and successive conditioning the expected trace exponential of the centred
sum times \(\theta\) is at most the dimension times \(e^{n\theta^2v}\).
Optimising Markov's inequality for both signs gives a tail at level \(u\) of at most twice
the dimension times \(\exp(-c\min(u^2/(nv),u/L))\). Integrate to get~\eqref{eq:matrix-avg}.

\begin{lemma}\label{lem:psd-restriction}
Assume~\eqref{eq:sparsity}. Let \(B_x\) be real positive semidefinite \(r\times r\) matrices with
\[
 r\le 8H^2/p,\qquad \E_\mu B_x\preceq I,\qquad B_x\preceq L^2I,\qquad L^2=Hp^{-1.31}.
\]
Then
\begin{equation}\label{eq:psd-result}
 \left\|\int J(v,x)B_x\,d\mu(x)\right\|_{\op}\le p^{0.32}
\end{equation}
outside a set of \(\pi\)-mass at most \(e^{-\tau}\), where \(\tau=(\log t)^4\).
\end{lemma}
\begin{proof}
We compare two batches of samples from the same random row. First put
\[
 w_x=\frac{1+\operatorname{tr}B_x/r}{1+\E_\mu\operatorname{tr}B_x/r},
 \qquad d\sigma=w\,d\mu,\qquad C_x=B_x/w_x,\qquad Z_x=C_x^{1/2}.
\]
Thus \(\sigma\le t^{10}\mu\), \(C_x\preceq2L^2I\) and \(\operatorname{tr} C_x\le2r\).
By~\eqref{eq:sparsity}, apart from \(\pi\)-mass \(e^{-D}\), \(J(v,x)d\sigma(x)/q\) is a
subprobability. Complete it to a law \(K_v\) with a dummy point where \(C_x=0\). Write
\[
 S_v=\E_{x\sim K_v}C_x=q^{-1}\int J(v,x)B_x\,d\mu(x),\qquad \lambda_v=\|S_v\|_{\op}.
\]
For any probability \(\nu\le e^D\pi\) on these rows,
\begin{equation}\label{eq:psd-predict}
 \E_\nu S_v\preceq 2I
\end{equation}
since \(\E_\nu J(v,x)\le q\) except on \(\mu\)-mass \(e^{-D}\) and \(L^2e^{-D}/q=o(1)\).

\smallskip
\noindent\emph{One sample.}
Fix \(x\). For each vector \(g\), conditioning on the violating rows in~\eqref{eq:psd-predict}
shows that
\[
 g^{\mathsf T} Z_x S_v Z_x g>2\|Z_x g\|^2
\]
holds on \(\pi\)-mass at most \(e^{-D}\). Conversely, if
\(\|Z_x S_v Z_x\|_{\op}>A=C_1(L^2+r/D)\), a standard Gaussian \(g\) witnesses this inequality
with probability at least \(e^{-D/2}\). Indeed its coordinate along a top eigenvector lies in
\([\sqrt{D/8},\sqrt{D/4}]\) with probability at least \(e^{-D/4}\). Given this event the left
side is at least \(AD/8\) while \(\E\|Z_xg\|^2\le 2r+DL^2\), by independence on the orthogonal
complement. Take \(C_1\) large and use Markov's inequality.

Thus the offending rows have mass at most \(e^{-D/2}\) for each \(x\). Integrating in \(x\)
and using \(K_v\le \sigma/q\) away from the dummy point, we may discard rows of mass at most
\(e^{-D/5}\) so that the exceptional \(K_v\)-mass on each remaining row is at most \(e^{-D/5}\).
For a unit top eigenvector \(b=b_v\) of \(S_v\), writing \(\E_v\) for expectation given \(v\),
\begin{equation}\label{eq:psd-one}
 \E_v b^{\mathsf T} C_x S_v C_x b\le A\lambda_v+t^{-500},
\end{equation}
since \(C_xS_vC_x\preceq A C_x\) on the good set and all norms are polynomially bounded.

\smallskip
\noindent\emph{Two batches.}
If the lemma fails, condition \(\pi\) on remaining rows with \(q\lambda_v>p^{0.32}\), a set of
mass at least \(e^{-2\tau}\). Given \(v\), draw \(x_1,\ldots,x_m,y_1,\ldots,y_m\) independently
from \(K_v\), where \(m=\lfloor D/(10^5\log t)\rfloor\). Reveal them in order, keeping \(v\)
hidden. Relative to independent draws from the equal mixture of \(\sigma\) and the dummy point,
each prefix has likelihood at most \((2/q)^{2m}\le e^{D/10}\) given \(v\). Except with probability
\(2me^{-D/10}\), all prefix marginal densities are at least \(e^{-D/10}\). By Bayes' rule the
posterior then stays below \(e^D\pi\), so the conditional mean of the next \(C\) is at most \(2I\)
by~\eqref{eq:psd-predict}. For the concentration bounds only, set subsequent summands to zero if
the posterior bound fails.

When \(0\preceq Y_i\preceq BI\) and \(\E_{i-1}Y_i\preceq aI\), take \(v=aB\) and
\(j=\lceil100\tau\rceil\) in~\eqref{eq:matrix-avg}. Markov's inequality gives, outside
probability \(e^{-100\tau}\),
\begin{equation}\label{eq:psd-chernoff}
 \left\|\sum_{i=1}^m Y_i\right\|_{\op}\le C(ma+B\tau).
\end{equation}

Stack \(Z_{x_i}\) vertically in \(X\), and \(Z_{y_i}\) in \(Y\). Set
\[
 K_i=Z_{y_i}X^{\mathsf T},\qquad T=100\sqrt{mA},\qquad
 P_i=\ind_{[0,T^2]}(K_iK_i^{\mathsf T}),
\]
and stack \(P_iK_i\) vertically in \(W\). Applying~\eqref{eq:psd-chernoff} first to \(C_{x_i}\)
gives \(\|X\|_{\op}^2\le K=C(m+L^2\tau)\). On this event the conditional means of
\[
 K_i^{\mathsf T}P_i K_i\preceq K_i^{\mathsf T}K_i=X C_{y_i}X^{\mathsf T}
\]
are at most \(2K I\), while each left side is at most \(T^2 I\). Applying~\eqref{eq:psd-chernoff}
to their sum \(W^{\mathsf T}W\) gives, outside probability \(3e^{-100\tau}\) including the stopping
error,
\begin{equation}\label{eq:psd-off}
 \|W\|_{\op}\le C\sqrt{mK+T^2\tau}\le C(m+\sqrt{mA\tau}).
\end{equation}

\smallskip
\noindent\emph{Testing the two batches.}
Fix \(v\), abbreviate \(\lambda=\lambda_v\), and set \(u=Xb,\ u_i'=Z_{y_i}b\). Independence gives
\(\E_v\langle u_i',K_i u\rangle=m\lambda^2\). Moreover,
\begin{align*}
 \E_v\|K_i^{\mathsf T}u_i'\|^2&\le mA\lambda+t^{-400},\\
 \E_v\|K_i u\|^2&\le mA\lambda+m(m-1)\lambda^3+t^{-400}.
\end{align*}
The first expectation is \(m\) times that in~\eqref{eq:psd-one}. Expanding the square of
\(Z_{y_i}\sum_j C_{x_j}b\) gives the same diagonal contribution and
\(b^{\mathsf T} S_v^3 b=\lambda^3\) per off-diagonal term. Since
\(\|(I-P_i)u_i'\|\le\|K_i^{\mathsf T}u_i'\|/T\), Cauchy--Schwarz bounds the loss from inserting
\(P_i\) by
\[
 \tfrac1{100}(\sqrt{mA}\lambda+m\lambda^2)+t^{-100}.
\]
Here \(\sqrt{A/m}\ll p^{-0.655}(\log t)^{1/2}=o(p^{0.32}/q)\) by the hypotheses. Summing over \(i\)
gives \(\E_v\langle Yb,W Xb\rangle\ge m^2\lambda^2/2\). On the other hand
\(\E_v\|Xb\|^2=\E_v\|Yb\|^2=m\lambda\). Averaging and using~\eqref{eq:psd-off}, with the
exceptional event absorbed by the polynomial bounds, gives
\[
 \tfrac12 m^2\E\lambda_v^2
 \le C(m+\sqrt{mA\tau})m\E\lambda_v+t^{-100}.
\]
This is impossible since \(q(1+\sqrt{A\tau/m})=O(p^{0.3449}(\log t)^{5/2})=o(p^{0.32})\) and every
selected row has \(q\lambda_v>p^{0.32}\).
\end{proof}

\section{Estimating a quadratic function of a neighbourhood}\label{sec:hybrid}

Assume that \(J\) is symmetric and satisfies~\eqref{eq:sparsity} with both laws equal to \(\mu\),
and that \(J\ind\le4p\). Put
\[
 h=8\ind-J\ind/p,\qquad f=\tfrac18\left(J/p+
     \frac{h\otimes h}{\E_\mu h}\right).
\]
Thus \(4\le h\le8\), \(f\ind=\ind\), \(1/4\le f\le2+J/(8p)\) and \(\|f_a\|_2^2\le 3/p\) for the row
\(f_a(x)=f(a,x)\).

Let \(r\le 2H^2/p\), \(\|z_x\|\le t^5\) in \(\mathbb R^r\), \(\E_\mu z_xz_x^{\mathsf T}\preceq I\)
and define
\[
 u_a=\int z_x f_a(x)\,d\mu(x).
\]
In particular \(\|u_a\|\le\sqrt{3/p}\). To estimate a quadratic function of the centred vector
\(u_a\), we use a Gaussian observation in one argument and independent samples from \(f_a\mu\) in
the other. Given \(a\), we observe
\[
 u_a+\sigma G,\qquad x_1,\ldots,x_N,\qquad
 \sigma^2=10^5/(pD),\qquad N=\lfloor D/(10^5\log t)\rfloor,
\]
where \(G\) is standard Gaussian and the \(x_i\) are independent samples from \(f_a\mu\),
independent of \(G\). The relative entropy between the observation laws of any two inputs is at
most \(6/(p\sigma^2)+N\log(12/p)\le D/1000\) for large \(t\). Lemma~\ref{lem:sdpi-local} with
\(S=D/2000\) therefore supplies a label for this joint observation. Each conditional law \(\pi\) of
\(a\) given the label satisfies \(\pi\le e^{4D/1000}\mu\le e^{D/10}\mu\). Under \(\pi\),
both~\eqref{eq:sdpi-mc} and Lemma~\ref{lem:sdpi-mat} hold for the joint observation. In particular,
Lemma~\ref{lem:psd-restriction} applies with row law \(\pi\), column law \(\mu\) and parameter
\(D/2\). All estimates below hold on every such label. Write
\[
 X=u_a-\E_\pi u_a,\quad a\sim\pi,\quad
 \eta=(pH)^{-1/2},\quad \gamma=p^{0.15},\quad
 L_-=\gamma\sqrt{H/p},\quad L_+=\gamma^{-1}\sqrt{H/p}.
\]
Take \(m=2\lceil100\log t\rceil+1\) as in Section~\ref{sec:sdpi-restriction}.
In \([j]\) norms with \(j=O(m)\) we may ignore events of probability \(O(e^{-c(\log t)^4})\)
at a cost smaller than any inverse power of \(t\), by Cauchy--Schwarz, whenever the
\([2j]\) norm is polynomially bounded.

Suppose a self-adjoint matrix function \(Y_x\) of polynomial dimension, fixed given \(a,G\), satisfies
\begin{equation}\label{eq:sample-var}
 \left\|\int f_a Y_x^2\,d\mu(x)\right\|_{[j]}\lesssim_{\log}\gamma^2/p,\qquad j\ge2m.
\end{equation}
Delete eigenvalues of absolute value above \(L_-\) and average the resulting matrices at the \(N\) samples.
This estimates \(\int f_aY_x\,d\mu(x)\) with \([j]\) error, for \(j=O(m)\), bounded up to logarithmic factors by
\begin{equation}\label{eq:sample-err}
 \sqrt{\gamma^2/(pH)}+L_-/H+\gamma^2/(pL_-)=3\gamma\eta .
\end{equation}
Apply~\eqref{eq:matrix-avg} conditionally for the first two terms. The last bounds the
bias since the absolute value of the deleted part is at most \(Y_x^2/L_-\).

\begin{lemma}\label{lem:linear-new}
For a linear map \(B\) into self-adjoint matrices of size at most \(4r\) put
\(b^2=\|\E_G B(G)^2\|_{\op}\). Then
\[
 \|B(X)\|_{[4m]}\lesssim_{\log} b\gamma\eta .
\]
\end{lemma}
\begin{proof}
Normalise \(b=1\), the zero case being immediate. For \(B_x=B(z_x)\) we have
\(\int B_x^2\,d\mu\preceq I\) by the covariance bound. Keep the part \(Y_x\) of \(B_x\) on absolute
eigenvalues up to \(L_+\). Lemma~\ref{lem:psd-restriction} applied to \(Y_x^2\) gives
\(\|\int f_aY_x^2\,d\mu\|_{\op}\le 2+p^{0.32}/(8p)\) off the exceptional set, and the bound
\(3/p\) holds everywhere. Thus~\eqref{eq:sample-var} holds with \(j=4m+2\). Moreover
\[
 \left\|\int f_a(B_x-Y_x)\,d\mu\right\|_{\op}\le3/(pL_+)=3\gamma\eta .
\]
The sample average in~\eqref{eq:sample-err}, less \(B(\E_\pi u_a)\), therefore estimates \(B(X)\)
to this order. Apply Lemma~\ref{lem:sdpi-mat} with the odd parameter \(2m+1\) and use monotonicity
of moments.
\end{proof}

\begin{lemma}\label{lem:quad-new}
For any four-tensor \(F\) of side length at most \(r\), with \(a(F)\) as in
Section~\ref{sec:sdpi-restriction},
\begin{equation}\label{eq:hybrid-main}
 \|F[X,X]-\E_\pi F[X,X]\|_{[2m]}
 \lesssim_{\log} a(F)\gamma\eta^2.
\end{equation}
\end{lemma}
\begin{proof}
Reduce to \(a(F)\le1\) and self-adjoint output by dilation, which changes the bounds for the four
flattenings by at most a constant. Use the notation
\[
 B_x=F[X,z_x],\qquad C_x=F[G,z_x],\qquad
 D_x=\E_G C_x^2,\qquad A_x=\eta^{-1}(B_x+\sigma C_x).
\]
Only \(A_x,D_x\) are needed by the estimator. We first record
\begin{equation}\label{eq:hybB}
 \int D_x\,d\mu\preceq CI,\quad
 \left\|\int C_x^2\,d\mu\right\|_{[2m]}\lesssim_{\log}1,\quad
 \left\|\int B_x^2\,d\mu\right\|_{[2m]}\lesssim_{\log}\gamma^2\eta^2.
\end{equation}
In each square we may replace \(z_x\) by an independent standard Gaussian \(G'\) by covariance
domination. The first bound follows from the single-output flattenings, the second
from~\eqref{eq:sdpi-chaos} and Jensen. For the third apply Lemma~\ref{lem:linear-new} to
\(F[X,G']\) at fixed \(G'\). The \(L^{4m}\) norm in \(G'\) of its parameter \(b\) is at most
\(\|F[G,G']\|_{[4m]}\), again by Jensen.

\smallskip
\noindent\emph{Scaling the covariance.}
Set
\[
 R_x=(I+D_x/L_+^2)^{-1/2},\qquad W_x=R_x^{-1}-I,\qquad \widetilde Y_x=R_xY_xR_x.
\]
Then \(R_xD_xR_x\preceq L_+^2I\) and \((I-R_x)^2\preceq W_x^2\preceq D_x/L_+^2\).
For \(Y=C,B\) put \(s=1,\gamma\eta\), respectively. The Gaussian series bound and
Lemma~\ref{lem:linear-new} applied to the same map give
\(\|\widetilde Y_x\|_{[4m]}\lesssim_{\log}sL_+\) uniformly, since
\(\E_G\widetilde C_x^2\preceq R_x D_xR_x\). We claim
\begin{equation}\label{eq:hybtilde}
 \left\|\int\widetilde Y_x^2\,d\mu\right\|_{[2m]}\lesssim_{\log}s^2,\qquad
 \left\|\int f_a(Y_x-\widetilde Y_x)\,d\mu\right\|_{[2m]}
       \lesssim_{\log}s/(pL_+).
\end{equation}
Indeed \(\widetilde Y=RY-\widetilde Y W\), so
\[
 \widetilde Y^2\preceq 2Y^2+2\|\widetilde Y\|_{\op}^2 D_x/L_+^2 .
\]
For the first claim use~\eqref{eq:hybB} and
\(\|\int h_xD_x\,d\mu\|_{[2m]}\le C\sup_x\|h_x\|_{L^{2m}}\) for scalar \(h_x\).
This follows by H\"older against the measure \(v^{\mathsf T}D_xv\,d\mu\) of bounded mass for each
unit \(v\), bounding the last integral by \(\int |h_x|^{2m}\|D_x\|_{\op}\,d\mu\) before taking
the supremum, since \(\|D_x\|_{\op}\) is polynomially bounded. For the second claim write
\(Y-\widetilde Y=(I-R)Y+\widetilde Y W\) and use operator Cauchy--Schwarz, \(f_a\le3/p\) and
\(\int W_x^2\,d\mu\preceq CI/L_+^2\).

\smallskip
\noindent\emph{Sampling.}
We verify~\eqref{eq:sample-var} for \(\widetilde A\) with \(j=2m\). For
\(\widetilde B/\eta\) this follows from~\eqref{eq:hybtilde} and \(f_a\le3/p\). Since
\(\sigma=O(\eta)\), it remains to check it for \(\widetilde C\). Fix \(G\), independent of \(a\),
and put \(M=1+\|\int\widetilde C_x^2\,d\mu\|_{\op}\). Apply Lemma~\ref{lem:psd-restriction} to
\[
 M^{-1}\widetilde C_x^2\ind\{\|\widetilde C_x\|_{\op}\le L_+(\log t)^4\},
\]
since \(L_+^2(\log t)^8\le H p^{-1.31}\). Thus the weighted integral before division by \(M\)
has norm at most \(CMp^{0.32}/p\) off the exceptional rows, and at most \(3M/p\) everywhere.
Take moments first in \(a\), then in \(G\), using~\eqref{eq:hybtilde}. The omitted part is
negligible since at each \(x\) the Gaussian series bound at order \(2\lceil(\log t)^5\rceil\)
gives a tail of at most \(e^{-(\log t)^4}\) at the cutoff. Integrate using \(f_a\le3/p\).

Multiply the average in~\eqref{eq:sample-err} by \(\eta\). By~\eqref{eq:hybtilde}, undoing the
scaling by \(R_x\) costs \(\lesssim_{\log}\eta/(pL_+)=\gamma\eta^2\). Subtracting
\(F[X+\sigma G,\E_\pi u_a]\) therefore estimates
\[
 \eta\int f_a A_x\,d\mu-F[X+\sigma G,\E_\pi u_a]
   = F[X,X]+\sigma F[G,X]
\]
with \([2m]\) error \(\lesssim_{\log}\gamma\eta^2\). The last term has the same bound by
conditioning on \(G\) and applying Lemma~\ref{lem:linear-new} and~\eqref{eq:sdpi-chaos}.
Lemma~\ref{lem:sdpi-mat} finishes the proof.
\end{proof}

\begin{corollary}\label{cor:hyb-bilin}
Let \(a,b\) be independent with law \(\mu\), each carrying its own independent label generated as
above, and write \(X_a,X_b\) for the vectors centred about their respective conditional means. With
\(M=\E X_a X_a^{\mathsf T}\) we have
\begin{equation}\label{eq:hyb-bilin}
 \E J(a,b)\langle X_a,X_b\rangle^2
 \lesssim_{\log}\sqrt q\left(\|M\|_{\HS}^2+
               \gamma\eta^2\|M\|_{\HS}\right)+t^{-100}.
\end{equation}
\end{corollary}
\begin{proof}
Fix the two labels. Lemmas~\ref{lem:linear-new} and~\ref{lem:quad-new} give the hypotheses of
Lemma~\ref{lem:mixed} with \(B\lesssim_{\log}\gamma\eta^2\), using scalar directions to bound the
covariance by \(O((\log t)^C\gamma^2\eta^2)\). Put \(g=\langle X_a,X_b\rangle\), \(s=\|g\|_2\)
under this conditional product law. Outside rows and columns of conditional mass at most
\(e^{-D/2}\) with degree above \(q\), apply Cauchy--Schwarz in the inner variable of each mixed
norm in~\eqref{eq:mixed-four}. This bounds \(\E Jg^2\) by
\[
 C(\log t)^C\sqrt q\,(s^2+\gamma\eta^2s)+t^{-110},
\]
including the exceptional pairs since \(|g|\le12/p\). Now average over the labels, using
\(\E s^2=\|M\|_{\HS}^2\) and Jensen's inequality.
\end{proof}

\section{The third moment and the choice of a vertex}\label{sec:third}

\subsection{A first moment estimate}\label{sec:blue-l1}

The following estimate will serve twice, first to bound the large eigenvalues and then to
correct a measure on a blue neighbourhood.

\begin{lemma}\label{lem:blue-l1}
Assume~\eqref{eq:sparsity}. Let \(u_v,z_x\in\mathbb R^r\), \(r\le t^{25}\), have norms at most
\(t^2\) and satisfy \(\E\|u_v\|^2,\E\|z_x\|^2\le1\). For \(g(v,x)=\langle u_v,z_x\rangle\)
under the product law,
\begin{equation}\label{eq:blue-l1}
 \E J|g|\lesssim_{\log} q^{3/4}\left(\E |g|+1/H\right).
\end{equation}
\end{lemma}
\begin{proof}
We may assume the vectors have norm at most one. Indeed, divide \(u_v\) by \(1+\|u_v\|\)
and weight its law by the same factor, normalising by a constant at most two. Do the same for
\(z_x\). Both first moments change by the same factor in \([1/4,1]\), and~\eqref{eq:sparsity}
holds with \(D/2\), which we relabel \(D\).

We refine the product law, stopping when the second moment can be controlled by the first.
At each step apply Lemma~\ref{lem:sdpi-local} independently to the two Gaussian observations
with \(S=D/(10^6\log t)\). Fix a pair of labels and put \(s=\|g\|_2\) for the resulting law.
By~\eqref{eq:sdpi-quadratic} and Lemma~\ref{lem:mixed},
\[
 g=g_1+g_2,\qquad
 \|g_1\|_{L_x^2 L_v^4}+\|g_2\|_{L_v^2 L_x^4}\le C m^4(s+1/S)=:M.
\]
We take at most \(N=\lceil1000\log t\rceil\) steps, with at most one further binary split per
step on one side, dropping only children of binary splits of relative mass below \(t^{-100}\). Thus each marginal
density is at most \(\exp(N(8S+100\log t))\le e^{D/2}\) relative to its initial law.
By~\eqref{eq:sparsity}, H\"older in each inner variable followed by Cauchy--Schwarz in the other
gives
\[
 \E J|g|\le q^{3/4}M+2e^{-D/2},
\]
where the last term covers the rows and columns of degree above \(q\), using \(|g|\le1\).

Stop if \(s\le1/S\). Otherwise let \(A\) consist of rows with \(\|g_2(v,\cdot)\|_4\le100M\),
and \(B\) of columns with \(\|g_1(\cdot,x)\|_4\le100M\). Each complement has mass at most
\(10^{-4}\). If \(A\times B\) carries at least half of \(\E g^2\), stop too, since
\[
 s/\sqrt2\le\|g\ind_{A\times B}\|_2
 \le(\E|g|)^{1/3}(200M)^{2/3}
\]
gives \(s\lesssim_{\log}\E|g|\). Thus~\eqref{eq:blue-l1} holds on every stopped branch.

Otherwise one of \(A^c,B^c\) carries at least a quarter of \(\E g^2\). Split on membership in
that set. By Cauchy--Schwarz the weighted sum of the two new \(L^2\) norms is at most
\((10^{-2}+\sqrt{3/4})s<0.9s\). Taking labels cannot increase this sum by Jensen.
Unfinished and dropped branches therefore contribute at most \(0.9^N+2Nt^{-100}\), negligible
compared with \(q^{3/4}/H\). Average the stopped estimates to conclude.
\end{proof}

\subsection{The spectrum of the red kernel}\label{sec:bands}

We now work throughout with the colouring and measure of Lemma~\ref{reduction}.
The kernel \(f\) from Section~\ref{sec:hybrid} satisfies \(f\ind=\ind\) and
\(f\succeq -C I/H\), since on mean-zero functions \(f\succeq J/(8p)\succeq-5I/(8k)\).
Write \(f=U+W+V\) for its spectral parts on the intervals
\[
 (\rho,\infty),\quad (1/H,\rho],\quad (-\infty,1/H],
 \qquad \rho=p^{-0.27}/H=o(1).
\]
We control \(U\) through its trace and \(W+V\) through the third moment. The key to using
only fourth moments is to keep \(\operatorname{tr}W^3\) itself in the covariance estimate below.

\begin{proposition}\label{prop:bands}
For all sufficiently large \(t\),
\[
 \operatorname{tr}U\le H p^{-0.25},\qquad
 \operatorname{tr}(W+V)_+^3\le C/(pH).
\]
\end{proposition}
\begin{proof}
Write \(L=\|U\|_{\HS}\). With \((\lambda_i,\varphi_i)\) the orthonormal spectral data for \(U\),
put
\[
 Z_a=(\sqrt{\lambda_i}\varphi_i(a))_i,\qquad
 \alpha^2=\E\|Z_a\|^2=\operatorname{tr} U\le L^2/\rho .
\]
Thus \(U(a,b)=\langle Z_a,Z_b\rangle\). Both \(L,\alpha\) are at least one since \(f\ind=\ind\),
and the dimension and \(\|Z_a\|^2\) are at most \(3/(p\rho^2)\) and \(\|f_a\|_2^2/\rho\),
respectively.

Apply Lemma~\ref{lem:blue-l1} to \(Z_a/\alpha,Z_b/\alpha\). Since \(f\le2+J/(8p)\),
\[
 L^2=\langle f,U\rangle_{\HS}
 \lesssim_{\log} L+(q^{3/4}/p)(L+\alpha^2/H)
 \le 3p^{-0.251}(L+p^{0.27}L^2).
\]
Absorbing the last term, including logarithmic factors, gives \(L\le p^{-0.26}\) and hence
\(\alpha^2\le H p^{-0.25}\).

As \(\operatorname{tr}V_+^3\le\|f\|_{\HS}^2/H\le3/(pH)\), it remains to treat \(W\).
Take \(z_x\) to be the vector of evaluations at \(x\) of an orthonormal eigenbasis for the
range of \(W\), assuming it is nonzero. Its dimension is at most \(H^2\|f\|_{\HS}^2\le2H^2/p\)
since \(f\ind=\ind\) and \(f\le2+1/(8p)\). Also \(\|z_x\|\le H\|f_x\|_2\le t^5\).
Use the labels of Section~\ref{sec:hybrid}, so \(u_a=\Lambda z_a\) with \(\Lambda\) the
diagonal matrix of eigenvalues of \(W\). Write \(X_a=u_a-m_a\) where \(m_a\) is the mean
given the label at \(a\). Put
\[
 T=\max\{\operatorname{tr}W^3,1/(pH)\},\qquad M=\E X_aX_a^{\mathsf T}.
\]
Since \(0\preceq M\preceq\E u_a u_a^{\mathsf T}=\Lambda^2\),
\begin{equation}\label{eq:feedback}
 \|M\|_{\HS}^2\le\operatorname{tr}W^4\le\rho T\le p^{0.73}T^2 .
\end{equation}
Thus~\eqref{eq:hyb-bilin}, Cauchy--Schwarz and \(\E J\le4p\) give, for independent labelled vertices,
\begin{align*}
 \E f(a,b)\langle X_a,X_b\rangle
 &\lesssim_{\log}\|M\|_{\HS}+\frac{q^{1/4}}{\sqrt p}
   \left(\|M\|_{\HS}+\sqrt{\gamma\eta^2\|M\|_{\HS}}\right)+t^{-40}\\
 &\lesssim_{\log} \left(p^{0.365}+p^{-0.251}
    (p^{0.365}+p^{0.2575})\right)T=o(T),
\end{align*}
using \(\eta^2\le T\) and \(\gamma=p^{0.15}\).

To undo centring, Bessel's inequality gives
\[
 \E\|m_a\|^2\le\E_l\Big\|\int f_a\,d\pi_l(a)\Big\|_2^2\le C(1+q/p).
\]
Indeed the mean row for each label is a probability density bounded by \(2+q/(8p)\)
except on mass \(e^{-D}\) by~\eqref{eq:sparsity}, and everywhere by \(3/p\).
The eigenfunction identities give
\[
 \E f(a,b)\langle u_a,u_b\rangle=\operatorname{tr}W^3,\qquad
 \E f(a,b)\langle m_a,u_b\rangle=\E\langle m_a,\Lambda m_a\rangle .
\]
For the term with two means condition on the vertices. Independence of the labels,
\(f\succeq-CI/H\) and Jensen give a lower bound of \(-(C/H)\E\|m_a\|^2\). Hence
\[
 \operatorname{tr}W^3\le o(T)+(2\rho+C/H)\E\|m_a\|^2=o(T),
\]
so \(T=1/(pH)\) for large \(t\).
\end{proof}

\subsection{Choosing a vertex}

\begin{proof}[Proof of Theorem~\ref{th:upper}]
Suppose the theorem fails and retain the notation above. Put \(\kappa=p^{0.65}\).
With \(Z_x,\alpha\) as in the proof of Proposition~\ref{prop:bands}, choose for each \(v\)
a vector \(w_v\) attaining
\[
 D_v=\max_{\|w\|\le1}\int (J_v(x)-\kappa)|\langle w,Z_x\rangle|\,d\mu(x).
\]
Applying Lemma~\ref{lem:blue-l1} to \(w_v,Z_x/\alpha\), and using
\(q^{3/4}(\log t)^C=o(\kappa)\), gives
\[
 \E D_v\lesssim_{\log} q^{3/4}\alpha/H=o(\sqrt{p/H})
\]
by Proposition~\ref{prop:bands}. Put \(R=(W+V)_+\). As \(J=8pf-p(h\otimes h)/\E h\),
\[
 \E\langle J_v,RJ_v\rangle=\|R^{1/2}J\|_{\HS}^2
 \le C p^2(\operatorname{tr} R^3+\rho)\le C p/H.
\]
Choose \(v\in\supp\mu\) with \(D_v\le\sqrt{p/H}\) and \(\langle J_v,RJ_v\rangle\le Cp/H\)
by Markov's inequality.

Write \(B_v=1-J_v\). Moving the red part of the term with coefficient \(\kappa\) to the
left gives, for every \(w\),
\[
 \left\langle w,\int J_v Z_x\,d\mu(x)\right\rangle
 \le 2\kappa\int B_v(x)|\langle w,Z_x\rangle|\,d\mu(x)+2\sqrt{p/H}\|w\|.
\]
The right side is the support function of the compact convex set
\[
 \left\{\int B_v y Z_x\,d\mu(x):|y|\le 2\kappa\right\}+\{e:\|e\|\le2\sqrt{p/H}\}.
\]
By separation the vector paired with \(w\) on the left belongs to this set. Choose the
corresponding \(y\) and put \(\Delta_0=-J_v+B_v y\). Then
\begin{align*}
 \langle\Delta_0,U\Delta_0\rangle
 &=\left\|\int\Delta_0(x)Z_x\,d\mu(x)\right\|^2\le4p/H,\\
 \langle\Delta_0,R\Delta_0\rangle
 &\le 2\langle J_v,RJ_v\rangle+8\rho\kappa^2\le C p/H,
\end{align*}
since \(\rho\kappa^2=p^{1.03}/H\). Moreover \(\|\Delta_0\|_2^2\le4p+4\kappa^2\) and
\(1+\Delta_0=B_v(1+y)\ge0\). For \(z=\E\Delta_0=O(\sqrt p)\), put
\(\Delta=(\Delta_0-z)/(1+z)\). This normalises the density and preserves blue support.
Centring decreases the quadratic form of \(f_+=U+R\) since \(\ind\) is an eigenfunction.
Using \(J/p\preceq8f_+\), we conclude that
\[
 \frac{k}{p}\langle\Delta,J\Delta\rangle+5\|\Delta\|_2^2
 \le C(kp/H+p)=o(k/t),
\]
contrary to~\eqref{stall}.
\end{proof}

\section*{Statement on AI}
The proofs of the main results were obtained by ChatGPT 6.3. Some earlier ideas came from the author's discussions with GPT-5.6 and GPT-6.1. The author is still polishing the manuscript.

\begingroup
\phantomsection

\endgroup
\end{document}